\documentclass[12pt]{article}%
\usepackage{amssymb}
\usepackage{amsfonts}
\usepackage{amsmath}
\usepackage{geometry}
\usepackage{graphicx}%
\providecommand{\U}[1]{\protect\rule{.1in}{.1in}}
\newtheorem{theorem}{Theorem}

\newtheorem{corollary}[theorem]{Corollary}

\newtheorem{definition}[theorem]{Definition}
\newtheorem{example}[theorem]{Example}

\newtheorem{lemma}[theorem]{Lemma}

\newtheorem{problem}[theorem]{Problem}

\newtheorem{remark}[theorem]{Remark}

\newenvironment{proof}[1][Proof]{\noindent\textbf{#1.} }{\ \rule{0.5em}{0.5em}}
\begin{document}

\title{Rational rotations of three dimensional Minkowski space: rotations, boosts and spinors}
\author{N J Wildberger\\School of Mathematics and Statistics UNSW Sydney}
\date{October 2026}
\maketitle

\begin{abstract}
We give an algebraic and projective account of the rotations and boosts of
three dimensional Minkowski space over a field of characteristic not two. No
angles, rapidities, circular or hyperbolic functions, or unit-vector
normalizations are required, and we bypass also Lie theory. On an affine chart
the main objects are the \textbf{half spread}, which measures the amount of a
transformation, and the \textbf{anchor}, a metrically antisymmetric matrix
which determines every rotation except a half turn. The associated
\textbf{cap} is a Cayley transform. Passing from anchors to projective
proportions removes the exceptional cases. The underlying four dimensional
algebra is the split quaternion algebra, here called the \textbf{dihedron
algebra}, and is canonically $M_{2}\left(  \mathbb{F}\right)  $. Its non-null
projective points form $PGL_{2}\left(  \mathbb{F}\right)  $, which maps
bijectively and multiplicatively onto $SO\left(  1,2,\mathbb{F}\right)  $.
Over $\mathbb{Q}$ the square class of the determinant is the spinor norm and
is onto $\mathbb{Q}^{\ast}/\left(  \mathbb{Q}^{\ast}\right)  ^{2}$, so
rational determinant-one matrices reach only a subgroup of infinite index.
Over $\mathbb{R}$ the positive-determinant component gives the usual
$SL_{2}\left(  \mathbb{R}\right)  $ double cover of the proper orthochronous
Lorentz group. The null quadric is the rank-one locus in $M_{2}$ and its two
rulings are the two projective spinor families. The theory is the Minkowski
companion to the Euclidean projective theory of \cite{WildbergerEuclidean}.

\end{abstract}

\section{Introduction}

\label{sec:intro}

Three dimensional Minkowski space \cite{Minkowski} has coordinates $\left(
t,r,s\right)  $ and quadrance
\[
Q\left(  t,r,s\right)  =t^{2}-r^{2}-s^{2}.
\]
Its determinant-one linear isometries form $SO\left(  1,2\right)  $. Over the
real numbers this group contains the ordinary spatial rotations, the Lorentz
boosts and the parabolic or null rotations.

The standard real theory uses angles for spatial rotations and rapidities for
boosts and considers this a chapter in Lie theory. This provides a useful
analytic orientation, but these concepts are not needed for the algebra. The
formulas of Euler, Rodrigues and Cayley \cite{Euler}, \cite{Rodrigues},
\cite{Cayley1} already suggest a description using only field arithmetic;
Rodrigues' composition law in particular predates Hamilton's quaternions
\cite{Gray}, \cite{AltmannScandal}. The purpose of this paper is to make that
description projective and to keep it over the ground field, in the spirit of
rational trigonometry and universal hyperbolic geometry \cite{WildbergerDP},
\cite{WildbergerUHG}. It means that computations are generally exact.

The main affine objects are the same as in the Euclidean companion
\cite{WildbergerEuclidean}. The \textbf{anchor} is a metrically antisymmetric
matrix $A_{v}$ attached to a vector $v$, defined in Section \ref{sec:anchors}.
The \textbf{cap} of an anchor $A$,
\[
c\left(  A\right)  =\left(  I+A\right)  \left(  I-A\right)  ^{-1},
\]
is a Cayley transform. The \textbf{half spread} of a transformation $\rho$,
\[
p\left(  \rho\right)  =\frac{3-\operatorname*{tr}\rho}{4},
\]
measures the amount of the transformation. For a cap with anchor vector $v$,
\[
p=\frac{Q\left(  v\right)  }{1+Q\left(  v\right)  }.
\]
Composition of transformations becomes a rational operation on anchor vectors.
Projectively, a non-null proportion $\left(  x:v\right)  =\left(
x:t:r:s\right)  $, that is a non-zero four-vector up to scaling with
$x^{2}+Q\left(  v\right)  \neq0$, determines the transformation
\[
\rho\left(  x:v\right)  =I+\frac{2\left(  xA_{v}+A_{v}^{2}\right)  }%
{x^{2}+Q\left(  v\right)  },
\]
which is the cap of $A_{v/x}$ when $x\neq0$.

Here is the simplest physical example. Take the projective proportion
\[
\left(  3:0:0:1\right)  .
\]
It gives
\[
\rho\left(  3:0:0:1\right)  =\frac{1}{4}\left(
\begin{array}
[c]{ccc}%
5 & 3 & 0\\
3 & 5 & 0\\
0 & 0 & 4
\end{array}
\right)  .
\]
This matrix preserves $t^{2}-r^{2}-s^{2}$, has determinant $1$, and fixes the
spacelike line $\left[  \left(  0,0,1\right)  \right]  $. It is the usual
boost in the $r$ direction with velocity $3/5$. Its half spread is
\[
p=\frac{-1}{3^{2}-1}=-\frac{1}{8}.
\]
The inverse is represented by $\left(  3:0:0:-1\right)  $. Composition with
another transformation is multiplication of two $2\times2$ matrices, or
equivalently a four component product of proportions.

\subsection*{The classical dictionary}

For comparison only, work over $\mathbb{R}$. If a rotation has timelike unit
axis $n$ and classical angle $\theta$, then on the affine chart
\[
v=n\tan\frac{\theta}{2},\qquad p=\sin^{2}\frac{\theta}{2}.
\]
These are the same formulas as in the Euclidean companion.

For a standard boost let $e$ be a spacelike unit vector fixed by the
transformation, so $Q\left(  e\right)  =-1$, and write the anchor vector as $a
e$. If $\varphi$ is the classical rapidity and $\beta$ the physical velocity,
then
\[
a=\tanh\frac{\varphi}{2},\qquad\beta=\tanh\varphi=\frac{2a}{1+a^{2}},
\]
while
\[
p=-\frac{a^{2}}{1-a^{2}} =-\sinh^{2}\frac{\varphi}{2}.
\]
These identities connect the algebraic parameters with the usual physical
ones. They are not definitions here.

The distinction between the anchor parameter $a$ and the physical velocity
$\beta$ is important. Collinear anchors compose by
\[
a_{12}=\frac{a_{1}+a_{2}}{1+a_{1}a_{2}},
\]
and substituting $\beta=2a/(1+a^{2})$ gives the Einstein law \cite{Einstein}
\[
\beta_{12}=\frac{\beta_{1}+\beta_{2}}{1+\beta_{1}\beta_{2}}.
\]
Thus velocity addition follows from the projective composition law.

\subsection*{The Lorentz group and its spin cover}

The four projective coordinates have a particularly simple matrix meaning:
\[
\mu\left(  x,t,r,s\right)  = \left(
\begin{array}
[c]{cc}%
x+s & r-t\\
r+t & x-s
\end{array}
\right)  , \qquad\det\mu=x^{2}+t^{2}-r^{2}-s^{2}.
\]
This is the split quaternion algebra, also called the coquaternion algebra; we
use the term \textbf{dihedron algebra} \cite{WildbergerDihedrons}.
Projectivizing the invertible matrices gives
\[
PGL_{2}\left(  \mathbb{F}\right)  \cong SO\left(  1,2,\mathbb{F}\right)  .
\]

Over $\mathbb{R}$ the sign of the determinant separates the two components of
$SO\left(  1,2,\mathbb{R}\right)  $. Positive determinant corresponds to the
proper orthochronous component $SO^{+}\left(  1,2\right)  $, which preserves
the direction of time (Section \ref{subsec:proportions}). After normalization
to determinant one this gives the familiar two-to-one map
\[
SL_{2}\left(  \mathbb{R}\right)  \longrightarrow SO^{+}\left(  1,2\right)  .
\]
Negative determinant gives the non-orthochronous component of $SO\left(
1,2,\mathbb{R}\right)  $. This distinction will reappear algebraically through
the half spread.

Over $\mathbb{Q}$ a rational projective matrix need not admit a rational
determinant-one representative. The obstruction is the square class of its
determinant, which is the spinor norm. This gives a sharper distinction
between projectivization and normalization than in the real theory.

The null proportions satisfy
\[
x^{2}+t^{2}-r^{2}-s^{2}=0.
\]
In the matrix model these are exactly the rank-one matrices. Their projective
quadric has two rulings, corresponding to the column and row spinor lines.
This makes spinors part of the projective geometry rather than an additional
analytic construction.

The paper follows the same general order as the Euclidean companion. Sections
\ref{sec:vector} and \ref{sec:anchors} develop the vector and anchor algebra.
Section \ref{sec:reflections} treats reflections and half turns. Sections
\ref{sec:cap}--\ref{sec:anchorrot} introduce the cap, half spread and anchor
of a rotation. Section \ref{sec:orientation} gives an algebraic orientation
test, and Section \ref{sec:product} gives the anchor product and velocity
addition. Section \ref{sec:breakdowns} isolates the limits of the affine
chart. Section \ref{sec:projective} passes to the matrix algebra and proves
the projective rotation theorem. Section \ref{sec:obstruction} studies the
spinor norm, causal type, spin and the rational obstruction.

\section{Quadrances, spreads and vector algebra}

\label{sec:vector}

Throughout, $\mathbb{F}$ is a field of characteristic not two, with
$\mathbb{F}=\mathbb{Q}$ primary. Vectors are row vectors $v\equiv\left(
t,r,s\right)  \in\mathbb{F}^{3}$, and the metrical structure is the
\textbf{Gram matrix}
\[
G\equiv\left(
\begin{array}
[c]{ccc}%
1 & 0 & 0\\
0 & -1 & 0\\
0 & 0 & -1
\end{array}
\right)  .
\]
Note $G^{2}=I$ and $\det G=1$; the second fact, shared with the Euclidean
signature $\left(  3,0\right)  $, underlies the parallel with
\cite{WildbergerEuclidean}. For a non-zero vector $v$ we write $\left[
v\right]  $ for the \textbf{line} it spans.

\begin{definition}
The \textbf{dot product} of $v_{1}$ and $v_{2}$ is
\[
\left\langle v_{1},v_{2}\right\rangle \equiv v_{1}Gv_{2}^{T}=t_{1}t_{2}%
-r_{1}r_{2}-s_{1}s_{2},
\]
and the \textbf{quadrance} of $v=\left(  t,r,s\right)  $ is $Q\left(
v\right)  \equiv\left\langle v,v\right\rangle =t^{2}-r^{2}-s^{2}$. Vectors are
\textbf{perpendicular} when $\left\langle v_{1},v_{2}\right\rangle =0$, and
$v$ is \textbf{null} when $Q\left(  v\right)  =0$. A non-null vector is
\textbf{timelike} when $Q\left(  v\right)  $ is positive and
\textbf{spacelike} when it is negative, over an ordered field.
\end{definition}

\begin{definition}
The \textbf{adjoint} of a row vector is $v^{\dagger}\equiv Gv^{T}$, and the
\textbf{adjoint} of a $3\times3$ matrix $M$ is $M^{\dagger}\equiv GM^{T}G$, so
that $\left\langle v_{1},v_{2}\right\rangle =v_{1}v_{2}^{\dagger}$ and
$\left(  MN\right)  ^{\dagger}=N^{\dagger}M^{\dagger}$.
\end{definition}

The adjoint replaces the transpose: passing to the Euclidean companion
replaces every adjoint by a transpose, and the Euclidean theory is the case
$G=I$.

\begin{theorem}
[Null vectors]Over every field of characteristic not two there exist non-zero
null vectors, for instance $\left(  1,1,0\right)  $. Over $\mathbb{Q}$ the
null lines are exactly the lines of the Pythagorean cone $t^{2}=r^{2}+s^{2}$,
parametrized by the projective line: every rational null line is $\left[
\left(  m^{2}+n^{2},m^{2}-n^{2},2mn\right)  \right]  $ for a unique point
$\left(  m:n\right)  $ of $P^{1}\left(  \mathbb{Q}\right)  $.
\end{theorem}

\begin{proof}
$Q\left(  1,1,0\right)  =1-1=0$. A null vector with $t=0$ has $r^{2}+s^{2}=0$,
hence over $\mathbb{Q}$ is zero; a non-zero rational null vector may be scaled
to $t=m^{2}+n^{2}$, and $\left(  m^{2}+n^{2}\right)  ^{2}=\left(  m^{2}%
-n^{2}\right)  ^{2}+\left(  2mn\right)  ^{2}$ with the classical
parametrization of Pythagorean triples gives the bijection.
\end{proof}

A non-zero null vector is perpendicular to itself. In the Euclidean theory
over $\mathbb{Q}$ there are no null vectors; here they are rational and
organize much of what follows.

\begin{definition}
The \textbf{spread} between non-null vectors $v_{1},v_{2}$ is
\[
s\left(  v_{1},v_{2}\right)  \equiv1-\frac{\left\langle v_{1},v_{2}%
\right\rangle ^{2}}{Q\left(  v_{1}\right)  Q\left(  v_{2}\right)  }.
\]

\end{definition}

The spread depends only on the lines spanned. For non-null vectors, $s\left(
v_{1},v_{2}\right)  =1$ precisely when $v_{1}$ and $v_{2}$ are perpendicular.
Over $\mathbb{Q}$ the spread is not confined to $\left[  0,1\right]  $;
Section \ref{subsec:existence} relates the causal character of an axis to the
range of half spreads of the rotations about it.

\begin{definition}
The \textbf{cross product} of $v_{1}$ and $v_{2}$ is
\[
v_{1}\times v_{2}\equiv\left(  r_{2}s_{1}-r_{1}s_{2},\;s_{1}t_{2}-t_{1}%
s_{2},\;t_{1}r_{2}-t_{2}r_{1}\right)  .
\]

\end{definition}

Compared with the Euclidean cross product, the first component is negated.
With this choice the cross product lemma $wA_{v}=v\times w$ of Section
\ref{sec:anchors} holds for the Minkowski anchor, exactly as in the Euclidean theory.

\begin{theorem}
[Vector algebra]For any vectors $u,v,w,z$ in $\mathbb{F}^{3}$:

1. (Scalar triple product) $\left\langle u\times v,w\right\rangle
=-\det\left(
\begin{array}
[c]{c}%
u\\
v\\
w
\end{array}
\right)  $, and in particular $\left\langle u\times v,u\right\rangle
=\left\langle u\times v,v\right\rangle =0$;

2. (Vector triple product) $u\times\left(  v\times w\right)  =\left\langle
u,w\right\rangle v-\left\langle u,v\right\rangle w$;

3. (Binet--Cauchy) $\left\langle u\times v,w\times z\right\rangle
=\left\langle u,w\right\rangle \left\langle v,z\right\rangle -\left\langle
u,z\right\rangle \left\langle v,w\right\rangle $.
\end{theorem}

\begin{proof}
Each side is multilinear, so it suffices to check standard basis vectors, a
finite computation.
\end{proof}

These identities, and the whole vector algebra of this section, extend to an
arbitrary non-degenerate symmetric bilinear form on $\mathbb{F}^{3}$, with the
corresponding generalised vector product; see the thesis of Notowidigdo
\cite{NotowidigdoThesis} and \cite{NotowidigdoWildbergerVP}. The Euclidean
form of \cite{WildbergerEuclidean} and the present Minkowski form are two instances.

The minus sign in part 1 is the basic signature change from the Euclidean
vector algebra. The remaining formulas keep the same form.

\begin{example}
Take $u=\left(  1,2,3\right)  $, $v=\left(  2,-1,1\right)  $, $w=\left(
1,0,0\right)  $, so $u\times v=\left(  -5,5,-5\right)  $. The scalar triple
product is
\[
\left\langle u\times v,w\right\rangle =-5=-\det\left(
\begin{array}
[c]{c}%
u\\
v\\
w
\end{array}
\right)  ,
\]
and $\left\langle u\times v,u\right\rangle =\left\langle u\times
v,v\right\rangle =0$. For the vector triple product, $v\times w=\left(
0,1,1\right)  $ and
\[
u\times\left(  v\times w\right)  =\left(  1,-1,1\right)  =\left\langle
u,w\right\rangle v-\left\langle u,v\right\rangle w=\left(  2,-1,1\right)
-\left(  1,0,0\right)  ,
\]
since $\left\langle u,w\right\rangle =\left\langle u,v\right\rangle =1$.
\end{example}

\begin{theorem}
[Lagrange identity]For any $v_{1},v_{2}$,
\[
\left\langle v_{1},v_{2}\right\rangle ^{2}+Q\left(  v_{1}\times v_{2}\right)
=Q\left(  v_{1}\right)  Q\left(  v_{2}\right)  ,
\]
and consequently for non-null $v_{1},v_{2}$,
\[
s\left(  v_{1},v_{2}\right)  =\frac{Q\left(  v_{1}\times v_{2}\right)
}{Q\left(  v_{1}\right)  Q\left(  v_{2}\right)  }.
\]

\end{theorem}

\begin{proof}
The Lagrange identity is Binet--Cauchy with $w=v_{1}$, $z=v_{2}$.
\end{proof}

\begin{example}
For $v_{1}=\left(  1,2,3\right)  $ and $v_{2}=\left(  2,-1,1\right)  $, we
have $Q\left(  v_{1}\right)  =-12$, $Q\left(  v_{2}\right)  =2$, $\left\langle
v_{1},v_{2}\right\rangle =1$, $v_{1}\times v_{2}=\left(  -5,5,-5\right)  $ of
quadrance $-25$. The Lagrange identity reads
\[
1-25=-24=\left(  -12\right)  \left(  2\right)  ,
\]
and $s\left(  v_{1},v_{2}\right)  =25/24>1$.
\end{example}

Two consequences recur. First, if $v_{1},v_{2}$ are non-null but $v_{1}\times
v_{2}$ is null and non-zero, then $s\left(  v_{1},v_{2}\right)  =0$ though the
lines are distinct: zero spread does not imply coincidence.

\begin{example}
The vectors $v_{1}=\left(  0,1,0\right)  $ and $v_{2}=\left(  1,1,1\right)  $
have quadrances $-1,-1$ and dot product $-1$, so $s\left(  v_{1},v_{2}\right)
=1-1/1=0$; $v_{1}\times v_{2}=\left(  -1,0,-1\right)  $ is null and non-zero.
In the Euclidean theory this requires a finite field; here it is rational.
\end{example}

Second, two perpendicular vectors can span a degenerate plane, and a cross
product of independent vectors can vanish in quadrance: the null cone is woven
through the vector algebra, and the non-nullity hypotheses of the coming
sections are genuine rational restrictions.

\begin{lemma}
[Vanishing lemma]Let $g$ and $h$ be polynomials in finitely many variables
with rational coefficients, with $h$ not the zero polynomial. If $g$ vanishes
at every rational point at which $h$ does not vanish, then $g$ is the zero polynomial.
\end{lemma}

\begin{proof}
The product $gh$ vanishes at every rational point. A polynomial over the
infinite field $\mathbb{Q}$ which vanishes everywhere is the zero polynomial,
by induction on the number of variables, since a non-zero polynomial in one
variable has only finitely many roots. Hence $gh=0$, and since the polynomial
ring has no zero divisors and $h\neq0$, $g=0$.
\end{proof}

An identity with integer coefficients which holds on a non-empty rational
generic locus therefore holds as a polynomial identity, and hence over every field.

\section{Anchors}

\label{sec:anchors}

\begin{definition}
The \textbf{anchor space} is $so\left(  1,2\right)  \equiv\left\{
A:A^{\dagger}=-A\right\}  $, and the \textbf{anchor} of $v=\left(
t,r,s\right)  $ is
\[
A_{v}\equiv\left(
\begin{array}
[c]{ccc}%
0 & s & -r\\
s & 0 & t\\
-r & -t & 0
\end{array}
\right)  .
\]

\end{definition}

The strictly upper triangular entries agree with the Euclidean anchor; the
lower triangle is re-signed so that $GA_{v}$ is antisymmetric, i.e.
$A_{v}^{\dagger}=-A_{v}$. The map $v\mapsto A_{v}$ is a linear bijection from
$\mathbb{F}^{3}$ onto $so\left(  1,2\right)  $, and the anchor acts on vectors
as a cross product:

\begin{lemma}
[Cross product lemma]For any $v,w$, $wA_{v}=v\times w$. In particular
$vA_{v}=0$.
\end{lemma}

\begin{proof}
Both sides are bilinear, so it suffices to check the nine basis cases.
\end{proof}

\begin{example}
For $v=\left(  1,2,3\right)  $,
\[
A_{v}=\left(
\begin{array}
[c]{ccc}%
0 & 3 & -2\\
3 & 0 & 1\\
-2 & -1 & 0
\end{array}
\right)  .
\]
With $w=\left(  2,-1,1\right)  $,
\[
wA_{v}=\left(  -5,5,-5\right)  =v\times w, \qquad vA_{v}=0.
\]

\end{example}

For row vectors $v$ and $w$, $w^{\dagger}v$ denotes the $3\times3$ matrix with
entries $\left(  w^{\dagger}v\right)  _{ij}=\left(  Gw^{T}\right)  _{i}v_{j}$.

\begin{theorem}
[Anchor product identity]For any $v,w$,
\[
A_{v}A_{w}=w^{\dagger}v-\left\langle v,w\right\rangle I.
\]

\end{theorem}

\begin{proof}
For any $x$, the cross product lemma and the vector triple product give
\[
x\left(  A_{v}A_{w}\right)  =\left(  v\times x\right)  A_{w}=w\times\left(
v\times x\right)  =\left\langle w,x\right\rangle v-\left\langle
w,v\right\rangle x=x\left(  w^{\dagger}v-\left\langle v,w\right\rangle
I\right)
\]
using $xw^{\dagger}=\left\langle x,w\right\rangle $, and two matrices agreeing
on all rows are equal.
\end{proof}

\begin{corollary}
For any $v,w$:

1. $A_{v}^{2}=v^{\dagger}v-Q\left(  v\right)  I$;

2. $A_{v}A_{w}-A_{w}A_{v}=w^{\dagger}v-v^{\dagger}w=A_{w\times v}$;

3. $A_{v}A_{w}A_{v}=-\left\langle v,w\right\rangle A_{v}$;

4. $\operatorname*{tr}\left(  A_{v}A_{w}\right)  =-2\left\langle
v,w\right\rangle $.
\end{corollary}

\begin{proof}
For 1, set $w=v$. For 2, subtract the identity from its swap; the result is
checked on basis vectors. For 3,
\[
A_{v}A_{w}A_{v}=\left(  w^{\dagger}v-\left\langle v,w\right\rangle I\right)
A_{v}=w^{\dagger}\left(  vA_{v}\right)  -\left\langle v,w\right\rangle
A_{v}=-\left\langle v,w\right\rangle A_{v}.
\]
For 4, $\operatorname*{tr}\left(  w^{\dagger}v\right)  =vGw^{T}=\left\langle
v,w\right\rangle $, so the trace of the identity is $\left\langle
v,w\right\rangle -3\left\langle v,w\right\rangle $.
\end{proof}

These are the Euclidean statements with $T$ replaced by $\dagger$.

\begin{example}
For $v=\left(  1,2,3\right)  $ and $w=\left(  2,-1,1\right)  $, with
$\left\langle v,w\right\rangle =1$ and $w^{\dagger}=\left(  2,1,-1\right)
^{T}$,
\[
A_{v}A_{w}=\left(
\begin{array}
[c]{ccc}%
1 & 4 & 6\\
1 & 1 & 3\\
-1 & -2 & -4
\end{array}
\right)  =w^{\dagger}v-\left\langle v,w\right\rangle I.
\]
Subtracting the reversed product gives $A_{v}A_{w}-A_{w}A_{v}=A_{w\times v}$
with $w\times v=\left(  5,-5,5\right)  $, and $\operatorname*{tr}\left(
A_{v}A_{w}\right)  =-2=-2\left\langle v,w\right\rangle $.
\end{example}

\begin{definition}
The \textbf{anchor form} of anchors $A,B$ is $A\cdot B\equiv-\frac{1}%
{2}\operatorname*{tr}\left(  AB\right)  $, and the \textbf{quadrance} of an
anchor is $Q\left(  A\right)  \equiv A\cdot A$.
\end{definition}

\begin{theorem}
[Isometry]For any $v,w$, $A_{v}\cdot A_{w}=\left\langle v,w\right\rangle $ and
$Q\left(  A_{v}\right)  =Q\left(  v\right)  $, so $v\mapsto A_{v}$ is an
isometry between $\mathbb{F}^{3}$ with the relativistic dot product and
$so\left(  1,2\right)  $ with the anchor form.
\end{theorem}

\begin{example}
Continuing with $v=\left(  1,2,3\right)  $, $w=\left(  2,-1,1\right)  $,
$A_{v}\cdot A_{w}=-\frac{1}{2}\left(  -2\right)  =1=\left\langle
v,w\right\rangle $, and since $\operatorname*{tr}\left(  A_{v}^{2}\right)
=24$, $Q\left(  A_{v}\right)  =-12=Q\left(  v\right)  $.
\end{example}

\begin{theorem}
[Characteristic polynomial of an anchor]The characteristic polynomial of
$A_{v}$ is
\[
\det\left(  XI-A_{v}\right)  =X^{3}+Q\left(  v\right)  X.
\]

\end{theorem}

\begin{proof}
The $X^{2}$ coefficient is $-\operatorname*{tr}A_{v}=0$; the $X$ coefficient
is the sum of principal $2\times2$ minors, $\left(  -s^{2}\right)  +\left(
-r^{2}\right)  +t^{2}=Q\left(  v\right)  $; and $\det A_{v}=\det G\cdot
\det\left(  GA_{v}\right)  =0$ since $GA_{v}$ is antisymmetric of odd size.
\end{proof}

\begin{example}
For $v=\left(  1,2,3\right)  $, $A_{v}$ has trace $0$, sum of principal
$2\times2$ minors $-12$, determinant $0$, so $\det\left(  XI-A_{v}\right)
=X^{3}-12X=X^{3}+Q\left(  v\right)  X$.
\end{example}

The characteristic polynomial is identical to the Euclidean one, with the
relativistic quadrance; every consequence drawn in \cite{WildbergerEuclidean}
---invertibility of $I\mp A$, quadratic reduction of the cap, half spread
identities---carries over verbatim.

\section{Reflections and half turns}

\label{sec:reflections}

A \textbf{rotation} of Minkowski three space is a matrix $\rho\in M_{3}\left(
\mathbb{F}\right)  $ satisfying
\[
\rho G\rho^{T}=G, \qquad\det\rho=1.
\]
Thus $\rho^{\dagger}=\rho^{-1}$, and rotations preserve the dot product. The
rotations form the group $SO\left(  1,2,\mathbb{F}\right)  $, also written
$SO\left(  1,2\right)  $; the matrices satisfying only $\rho G\rho^{T}=G$ form
the group $O\left(  1,2\right)  $.

\begin{lemma}
[Fixed direction]Every rotation $\rho\in SO\left(  1,2,\mathbb{F}\right)  $
has eigenvalue $1$.
\end{lemma}

\begin{proof}
Using $\det\rho=1$, then $\rho^{-1}=G\rho^{T}G$ with $\det G^{2}=1$, then
transposition,
\[
\det\left(  \rho-I\right)  =\det\rho\det\left(  I-\rho^{-1}\right)
=\det\left(  G\left(  I-\rho^{T}\right)  G\right)  =\det\left(  I-\rho\right)
=\left(  -1\right)  ^{3}\det\left(  \rho-I\right)  .
\]
The characteristic is not two, so $\det\left(  \rho-I\right)  =0$.
\end{proof}

A non-zero fixed vector determines a fixed line, which we call an
\textbf{axis}. Its causal type may be timelike, spacelike or null.

\begin{definition}
For a non-null vector $v$, the \textbf{reflection} \textbf{in the hyperplane
of} $v$ is
\[
\sigma_{v}\equiv I-\frac{2}{Q\left(  v\right)  }v^{\dagger}v.
\]

\end{definition}

Since $\sigma_{\lambda v}=\sigma_{v}$, the reflection depends only on the line
$\left[  v\right]  $.

\begin{theorem}
[Reflections]For a non-null vector $v$:

1. $\sigma_{v}$ is self-adjoint, $\sigma_{v}^{\dagger}=\sigma_{v}$, and
$\sigma_{v}^{2}=I$;

2. $v\sigma_{v}=-v$;

3. $w\sigma_{v}=w$ precisely when $\left\langle w,v\right\rangle =0$;

4. $\sigma_{v}\in O\left(  1,2\right)  $: $\left\langle w_{1}\sigma_{v}%
,w_{2}\sigma_{v}\right\rangle =\left\langle w_{1},w_{2}\right\rangle $;

5. $\det\sigma_{v}=-1$.
\end{theorem}

\begin{proof}
Self-adjointness is visible, and $\left(  v^{\dagger}v\right)  \left(
v^{\dagger}v\right)  =v^{\dagger}\left(  vGv^{T}\right)  v=Q\left(  v\right)
v^{\dagger}v$, so
\[
\sigma_{v}^{2}=I-\frac{4}{Q\left(  v\right)  }v^{\dagger}v+\frac{4}{Q\left(
v\right)  ^{2}}Q\left(  v\right)  v^{\dagger}v=I,
\]
giving 1, and 4 follows since $\sigma_{v}^{\dagger}\sigma_{v}=\sigma_{v}%
^{2}=I$. For 2 and 3, $w\sigma_{v}=w-\frac{2\left\langle w,v\right\rangle
}{Q\left(  v\right)  }v$. For 5: since $v$ is non-null, $v$ does not lie in
the plane $v^{\perp}\equiv\left\{  w:\left\langle w,v\right\rangle =0\right\}
$, so $\mathbb{F}^{3}=\left[  v\right]  \oplus v^{\perp}$, and in a basis
adapted to this decomposition the matrix of $\sigma_{v}$ is
$\operatorname*{diag}\left(  -1,1,1\right)  $ by 2 and 3.
\end{proof}

Non-nullity is now a rational restriction: for the null vector $v=\left(
1,1,0\right)  $, the plane $v^{\perp}=\left\{  \left(  t,t,s\right)  \right\}
$ contains $v$, and there is no reflection interchanging the sides of that
plane along $v$. Null lines have no mirrors.

\begin{example}
The vector $v=\left(  2,1,1\right)  $ is timelike with $Q\left(  v\right)
=2$, and since $2/Q\left(  v\right)  =1$ its reflection is
\[
\sigma_{v}=I-v^{\dagger}v=\left(
\begin{array}
[c]{ccc}%
-3 & -2 & -2\\
2 & 2 & 1\\
2 & 1 & 2
\end{array}
\right)  .
\]
It reverses $v$: $v\sigma_{v}=\left(  -2,-1,-1\right)  =-v$; it fixes
$w=\left(  1,1,1\right)  $, for which $\left\langle w,v\right\rangle =0$; and
$\det\sigma_{v}=-1$.
\end{example}

\begin{definition}
For a non-null vector $v$, the \textbf{half turn} about $\left[  v\right]  $
is
\[
\rho_{\left[  v\right]  }\equiv-\sigma_{v}=-I+\frac{2}{Q\left(  v\right)
}v^{\dagger}v.
\]

\end{definition}

\begin{theorem}
[Half turns]For a non-null vector $v$: $\rho_{\left[  v\right]  }\in SO\left(
1,2\right)  $, fixes $v$, negates every vector perpendicular to $v$, and
satisfies $\rho_{\left[  v\right]  }^{2}=I$. It is the unique $3\times3$
matrix which fixes $v$ and negates every vector perpendicular to $v$, and its
fixed vectors are exactly the vectors of $\left[  v\right]  $ together with
$0$. Consequently distinct non-null lines have distinct half turns.
\end{theorem}

\begin{proof}
The first assertions follow from the reflections theorem after multiplication
by $-I$, which preserves the dot product, using $\det\left(  -\sigma
_{v}\right)  =\left(  -1\right)  ^{3}\det\sigma_{v}=1$. Since $\mathbb{F}%
^{3}=\left[  v\right]  \oplus v^{\perp}$, a matrix is determined by its action
on $v$ and on $v^{\perp}$, which gives uniqueness. Writing any vector as
$w=\lambda v+w^{\prime}$ with $w^{\prime}\in v^{\perp}$, we have
$w\rho_{\left[  v\right]  }=\lambda v-w^{\prime}$, which equals $w$ precisely
when $2w^{\prime}=0$, that is $w^{\prime}=0$. So the line $\left[  v\right]  $
is recovered from $\rho_{\left[  v\right]  }$.
\end{proof}

\begin{example}
For the same $v=\left(  2,1,1\right)  $,
\[
\rho_{\left[  v\right]  }=-\sigma_{v}=\left(
\begin{array}
[c]{ccc}%
3 & 2 & 2\\
-2 & -2 & -1\\
-2 & -1 & -2
\end{array}
\right)  \in SO\left(  1,2\right)  ,
\]
fixing $v$ and negating perpendicular vectors: $v\rho_{\left[  v\right]  }=v$,
$\left(  1,1,1\right)  \rho_{\left[  v\right]  }=\left(  -1,-1,-1\right)  $.
Rows have quadrances $1,-1,-1$, trace $-1$, and half spread $p=\left(
3-\left(  -1\right)  \right)  /4=1$.
\end{example}

\begin{theorem}
[Two reflections theorem]Every rotation $\rho\in SO\left(  1,2,\mathbb{F}%
\right)  $ is a product $\rho=\sigma_{v_{1}}\sigma_{v_{2}}$ of two reflections
in non-null vectors, and conversely every such product is a rotation. The
factorization is not unique.
\end{theorem}

The converse is immediate: a product of two elements of $O\left(  1,2\right)
$ each of determinant $-1$ lies in $SO\left(  1,2\right)  $. The direct
statement is proved in Section \ref{subsec:tworeflproof}, where the
factorization is constructed from the anchor of $\rho$ and its freedom is made precise.

\begin{theorem}
[Axis of a composition]If $v_{1},v_{2}$ are non-null and independent, then
$\sigma_{v_{1}}\sigma_{v_{2}}$ fixes every vector on the line $\left[
v_{1}\times v_{2}\right]  $.
\end{theorem}

\begin{proof}
$v_{1}\times v_{2}$ is perpendicular to both $v_{1}$ and $v_{2}$, so it is
fixed by both reflections.
\end{proof}

\begin{example}
Let $v_{1}=\left(  1,2,3\right)  $, $v_{2}=\left(  2,-1,1\right)  $, with
quadrances $-12,2$ and dot product $\left\langle v_{1},v_{2}\right\rangle =1$.
Then
\[
\sigma_{v_{1}}=\frac{1}{6}\left(
\begin{array}
[c]{ccc}%
7 & 2 & 3\\
-2 & 2 & -6\\
-3 & -6 & -3
\end{array}
\right)  ,\qquad\sigma_{v_{2}}=\left(
\begin{array}
[c]{ccc}%
-3 & 2 & -2\\
-2 & 2 & -1\\
2 & -1 & 2
\end{array}
\right)  ,
\]
and
\[
\sigma_{v_{1}}\sigma_{v_{2}}=\frac{1}{6}\left(
\begin{array}
[c]{ccc}%
-19 & 15 & -10\\
-10 & 6 & -10\\
15 & -15 & 6
\end{array}
\right)  \in SO\left(  1,2\right)  ,
\]
with fixed vector $v_{1}\times v_{2}=\left(  -5,5,-5\right)  $, i.e. the line
$\left[  \left(  1,-1,1\right)  \right]  $: indeed $\left(  1,-1,1\right)
\sigma_{v_{1}}\sigma_{v_{2}}=\left(  1,-1,1\right)  $.
\end{example}

\section{The cap of an anchor}

\label{sec:cap}

\begin{definition}
The \textbf{cap} of an anchor $A$ is
\[
c\left(  A\right)  \equiv\left(  I+A\right)  \left(  I-A\right)  ^{-1}
\]
whenever $I-A$ is invertible.
\end{definition}

This is a form of the classical Cayley transform \cite{Cayley1}. The
characteristic polynomial $X^{3}+Q\left(  v\right)  X$ at $X=\pm1$ gives
\[
\det\left(  I-A_{v}\right)  =\det\left(  I+A_{v}\right)  =1+Q\left(  v\right)
,
\]
so the cap of $A_{v}$ is defined precisely when $Q\left(  v\right)  \neq-1$.
Over $\mathbb{Q}$ this excluded set is a non-empty quadric containing every
unit spacelike direction. Projectivization in Section \ref{sec:projective}
places it in its natural setting.

\begin{lemma}
If $Q\equiv Q\left(  v\right)  \neq-1$ and $A\equiv A_{v}$, then
\[
\left(  I-A\right)  ^{-1}=I+\frac{A+A^{2}}{1+Q}.
\]

\end{lemma}

\begin{proof}
Using $A^{3}=-QA$ from the characteristic polynomial,
\[
\left(  I-A\right)  \left(  \left(  1+Q\right)  I+A+A^{2}\right)  =\left(
1+Q\right)  I+A+A^{2}-\left(  1+Q\right)  A-A^{2}-A^{3}=\left(  1+Q\right)
I.
\]

\end{proof}

\begin{theorem}
[Quadratic reduction]If $Q\equiv Q\left(  v\right)  \neq-1$ and $A\equiv
A_{v}$, then
\[
c\left(  A\right)  =I+\frac{2}{1+Q}\left(  A+A^{2}\right)  .
\]

\end{theorem}

\begin{proof}
By the lemma,
\[
c\left(  A\right)  =\left(  I+A\right)  \left(  I+\frac{A+A^{2}}{1+Q}\right)
=I+A+\frac{A+2A^{2}+A^{3}}{1+Q}=I+A+\frac{\left(  1-Q\right)  A+2A^{2}}%
{1+Q}=I+\frac{2\left(  A+A^{2}\right)  }{1+Q}.
\]

\end{proof}

In coordinates, with $v=\left(  t,r,s\right)  $, $Q=t^{2}-r^{2}-s^{2}$:
\[
c\left(  A_{v}\right)  =\frac{1}{1+Q}\left(
\begin{array}
[c]{ccc}%
t^{2}+r^{2}+s^{2}+1 & 2\left(  s+tr\right)  & 2\left(  ts-r\right) \\
2\left(  s-tr\right)  & 1-t^{2}-r^{2}+s^{2} & 2\left(  t-rs\right) \\
-2\left(  r+st\right)  & -2\left(  t+rs\right)  & 1-t^{2}+r^{2}-s^{2}%
\end{array}
\right)  .
\]

\begin{theorem}
[Caps are rotations]If $Q\left(  v\right)  \neq-1$ and $\rho\equiv c\left(
A_{v}\right)  $, then:

1. $\rho\in SO\left(  1,2\right)  $;

2. $v\rho=v$;

3. the characteristic polynomial of $\rho$ is
\[
\left(  X-1\right)  \left(  X^{2}-2\frac{1-Q}{1+Q}X+1\right)  ;
\]

4. $-1$ is not an eigenvalue of $\rho$, so no cap is a half turn;

5. the cap is injective: $c\left(  A\right)  $ determines $A$.
\end{theorem}

\begin{proof}
For 1, the factors $I\pm A$ and their inverses are commuting polynomials in
$A$, and $\left(  I+A\right)  ^{\dagger}=I-A$, so
\[
\rho^{\dagger}\rho=\left(  I-A\right)  \left(  I+A\right)  ^{-1}\left(
I+A\right)  \left(  I-A\right)  ^{-1}=I,
\]
the isometry condition, while $\det\rho=\det\left(  I+A\right)  /\det\left(
I-A\right)  =1$. For 2, $vA=0$. For 3, $\operatorname*{tr}\rho=3+\frac{2}%
{1+Q}\left(  \operatorname*{tr}A+\operatorname*{tr}A^{2}\right)  =3-\frac
{4Q}{1+Q}=\frac{3-Q}{1+Q}$, using $\operatorname*{tr}A^{2}=-2Q$. For 4, the
quadratic factor at $X=-1$ is $\frac{4}{1+Q}\neq0$, while a half turn negates
the non-zero plane $v^{\perp}$. For 5, the map $w\mapsto\left(  I+w\right)
\left(  I-w\right)  ^{-1}$ is inverted by $z\mapsto\left(  z-I\right)  \left(
z+I\right)  ^{-1}$, defined on $\rho$ by 4.
\end{proof}

\begin{example}
Take $v=\left(  0,1,1\right)  $, spacelike with $Q=-2$, so $2/\left(
1+Q\right)  =-2$. Then
\[
A_{v}=\left(
\begin{array}
[c]{ccc}%
0 & 1 & -1\\
1 & 0 & 0\\
-1 & 0 & 0
\end{array}
\right)  ,\qquad A_{v}^{2}=\left(
\begin{array}
[c]{ccc}%
2 & 0 & 0\\
0 & 1 & -1\\
0 & -1 & 1
\end{array}
\right)  ,
\]
and
\[
c\left(  A_{v}\right)  =I-2\left(  A_{v}+A_{v}^{2}\right)  =\left(
\begin{array}
[c]{ccc}%
-3 & -2 & 2\\
-2 & -1 & 2\\
2 & 2 & -1
\end{array}
\right)  .
\]
Rows have quadrances $1,-1,-1$, and $\left(  0,1,1\right)  c\left(
A_{v}\right)  =\left(  0,1,1\right)  $.
\end{example}

\begin{example}
[A spatial rotation]$v=\left(  1,0,0\right)  $ is timelike with $Q=1$, and
\[
c\left(  A_{v}\right)  =\left(
\begin{array}
[c]{ccc}%
1 & 0 & 0\\
0 & 0 & 1\\
0 & -1 & 0
\end{array}
\right)
\]
is the quarter turn of the spatial $\left(  r,s\right)  $ plane, fixing the
time axis. Purely spatial rotations embed in the relativistic theory with
Euclidean arithmetic intact.
\end{example}

\begin{example}
[A boost]The unit spacelike vector $v=\left(  0,0,1\right)  $ lies on the
excluded affine quadric $Q=-1$, so it is not itself an anchor of a cap. The
same fixed line may be represented by the anchor vector $\frac{1}{3}v$, with
$Q=-1/9$, and
\[
c\left(  A_{\left(  0,0,1/3\right)  }\right)  =\frac{1}{4}\left(
\begin{array}
[c]{ccc}%
5 & 3 & 0\\
3 & 5 & 0\\
0 & 0 & 4
\end{array}
\right)
\]
is the Lorentz boost of velocity $3/5$: it preserves $t^{2}-r^{2}-s^{2}$, its
rows have quadrances $1,-1,-1$, and its half spread is $p=-1/8$. In the proper
orthochronous component, negative half spread is the boost range (Section
\ref{subsec:existence}).
\end{example}

\begin{example}
[A parabolic rotation]The null anchor has a cap, and it is unipotent: if
$Q\left(  v\right)  =0$, then $c\left(  A_{v}\right)  =I+2\left(  A_{v}%
+A_{v}^{2}\right)  $ with characteristic polynomial $\left(  X-1\right)  ^{3}%
$. For $v=\left(  1,1,0\right)  $,
\[
c\left(  A_{v}\right)  =\left(
\begin{array}
[c]{ccc}%
3 & 2 & -2\\
-2 & -1 & 2\\
-2 & -2 & 1
\end{array}
\right)
\]
is a rotation fixing $v$, all eigenvalues $1$, satisfying $\left(
\rho-I\right)  ^{3}=0$, not the identity. These are the null rotations of
relativistic physics; in the Euclidean theory they exist only over finite fields.
\end{example}

Part 4 identifies one limitation of the cap: its image omits every half turn.
The excluded quadric $Q=-1$ is a second, on the domain side. Both, and more,
are removed in Section \ref{sec:projective}; until then we develop the affine
theory, where the computational content lies.

\section{Half spreads}

\label{sec:halfspread}

\begin{definition}
The \textbf{half spread} of a rotation $\rho\in SO\left(  1,2\right)  $ is
\[
p\left(  \rho\right)  \equiv\frac{3-\operatorname*{tr}\rho}{4}.
\]

\end{definition}

\begin{theorem}
[Half spread identities]If $\rho=c\left(  A_{v}\right)  $ with $Q\equiv
Q\left(  v\right)  \neq-1$, then $p\equiv p\left(  \rho\right)  $ satisfies
\[
p=\frac{Q}{1+Q},\qquad1-p=\frac{1}{1+Q},\qquad1-2p=\frac{1-Q}{1+Q},\qquad
p\left(  1-p\right)  =\frac{Q}{\left(  1+Q\right)  ^{2}},
\]
and $p\neq1$, with $Q=p/\left(  1-p\right)  $. The characteristic polynomial
of any rotation $\rho$ is
\[
\left(  X-1\right)  \left(  X^{2}-2\left(  1-2p\left(  \rho\right)  \right)
X+1\right)  .
\]
If $\rho$ is a half turn, then $p\left(  \rho\right)  =1$.
\end{theorem}

\begin{proof}
For a cap, the trace formula of Section \ref{sec:cap} gives $p=\frac{1}%
{4}\left(  3-\frac{3-Q}{1+Q}\right)  =\frac{Q}{1+Q}$, and the remaining
identities follow by field arithmetic; $p=1$ would force $1=0$. By the
fixed-direction lemma of Section \ref{sec:reflections}, every rotation has
$X-1$ as a factor of its characteristic polynomial. Since $\det\rho=1$, the
remaining quadratic factor has constant term $1$, so it is $X^{2}-\alpha X+1$,
and comparing $X^{2}$ coefficients gives $\alpha=\operatorname*{tr}%
\rho-1=2-4p$. A half turn has trace $-1$ and hence $p=1$.
\end{proof}

\begin{lemma}
[Half turn lemma]A rotation $\rho\in SO\left(  1,2,\mathbb{F}\right)  $ has
$p\left(  \rho\right)  =1$ precisely when it is a half turn. In that case
$\rho=\rho_{\left[  f\right]  }$, where $\left[  f\right]  $ is the fixed line
of $\rho$, and $f$ is non-null.
\end{lemma}

\begin{proof}
A half turn has $p=1$ by the half spread identities, so suppose $p\left(
\rho\right)  =1$. Then the characteristic polynomial of $\rho$ is $\left(
X-1\right)  \left(  X+1\right)  ^{2}$.

\emph{Step 1: the fixed line.} The root $1$ is simple, since $\left(
X+1\right)  ^{2}$ takes the value $4\neq0$ at $X=1$. So the eigenvalue $1$ has
a one dimensional eigenspace $\left[  f\right]  $, and $f\neq0$ is fixed by
$\rho$.

\emph{Step 2: an invariant complement.} Let $W\equiv\left\{  w:w\left(
\rho+I\right)  ^{2}=0\right\}  $. Since $\rho$ commutes with $\left(
\rho+I\right)  ^{2}$, $W$ is invariant under $\rho$. The polynomial identity
\[
\left(  X+1\right)  ^{2}-\left(  X-1\right)  \left(  X+3\right)  =4
\]
gives, for every vector $w$,
\[
w=\tfrac{1}{4}w\left(  \rho+I\right)  ^{2}-\tfrac{1}{4}w\left(  \rho-I\right)
\left(  \rho+3I\right)  .
\]
By the Cayley--Hamilton theorem $\left(  \rho-I\right)  \left(  \rho+I\right)
^{2}=0$, so the first term is fixed by $\rho$ and the second lies in $W$. If
$w$ is both fixed and in $W$, both terms vanish and $w=0$. Hence
$\mathbb{F}^{3}=\left[  f\right]  \oplus W$, and $W$ has dimension two.

\emph{Step 3: $W=f^{\perp}$, and $f$ is non-null.} Let $w\in W$ and put
$g\equiv w\left(  \rho+I\right)  $, so that $g\left(  \rho+I\right)  =0$, that
is $g\rho=-g$, and $w\rho=-w+g$. Since $\rho$ preserves the dot product and
fixes $f$,
\[
\left\langle f,g\right\rangle =\left\langle f\rho,g\rho\right\rangle
=-\left\langle f,g\right\rangle ,
\]
so $\left\langle f,g\right\rangle =0$; and then
\[
\left\langle f,w\right\rangle =\left\langle f\rho,w\rho\right\rangle
=\left\langle f,-w+g\right\rangle =-\left\langle f,w\right\rangle ,
\]
so $\left\langle f,w\right\rangle =0$. Thus $W\subseteq f^{\perp}$. Since the
form is non-degenerate and $f\neq0$, $f^{\perp}$ has dimension two, so
$W=f^{\perp}$. As $f\notin W$ by Step 2, $f\notin f^{\perp}$, that is
$Q\left(  f\right)  \neq0$.

\emph{Step 4: $\rho$ acts on $W$ as $-I$.} Write $B$ for the restriction of
the dot product to $W$. It is non-degenerate: a vector of $W$ perpendicular to
all of $W$ is also perpendicular to $f$, hence to all of $\mathbb{F}^{3}$, and
so is $0$. Choose a non-null $e_{1}\in W$ (one exists, for if $B\left(
x,x\right)  =0$ for all $x\in W$ then $B=0$ by polarization), and let $e_{2}$
span the line of $W$ perpendicular to $e_{1}$; $e_{2}$ is non-null by
non-degeneracy. Put $a\equiv B\left(  e_{1},e_{1}\right)  $ and $b\equiv
B\left(  e_{2},e_{2}\right)  $, both non-zero.

Let $\sigma$ be the restriction of $-\rho$ to $W$. In the basis $f,e_{1}%
,e_{2}$ the matrix of $\rho$ is block diagonal, so $1=\det\rho=\det\left(
-\sigma\right)  =\det\sigma$, and $\sigma$ has characteristic polynomial
$\left(  X-1\right)  ^{2}$. By the Cayley--Hamilton theorem $\sigma
^{2}-2\sigma+I=0$, so $N\equiv\sigma-I$ satisfies $N^{2}=0$, and $\sigma
^{-1}=2I-\sigma$. Since $\sigma$ preserves $B$,
\[
B\left(  x\sigma,y\right)  =B\left(  x,y\sigma^{-1}\right)  =B\left(
x,y\left(  2I-\sigma\right)  \right)  ,
\]
and subtracting $B\left(  x,y\right)  $ from both sides gives
\[
B\left(  xN,y\right)  =-B\left(  x,yN\right)  \qquad\text{for all }x,y\in W.
\]
Write $e_{i}N=n_{i1}e_{1}+n_{i2}e_{2}$. Taking $x=e_{i}$, $y=e_{j}$ gives
$n_{ij}B\left(  e_{j},e_{j}\right)  =-n_{ji}B\left(  e_{i},e_{i}\right)  $.
For $i=j$ this gives $n_{11}=n_{22}=0$, and for $i=1,j=2$ it gives
$n_{21}=-\frac{b}{a}n_{12}$. Hence
\[
N=\left(
\begin{array}
[c]{cc}%
0 & n_{12}\\
-\frac{b}{a}n_{12} & 0
\end{array}
\right)  ,\qquad N^{2}=-\frac{b}{a}n_{12}^{2}I,
\]
and $N^{2}=0$ forces $n_{12}=0$, so $N=0$. Thus $\sigma=I$, and $\rho$ negates
every vector of $W=f^{\perp}$.

\emph{Conclusion.} $\rho$ fixes the non-null vector $f$ and negates every
vector perpendicular to $f$, so $\rho=\rho_{\left[  f\right]  }$ by the
uniqueness in the half turns theorem of Section \ref{sec:reflections}.
\end{proof}

Over $\mathbb{Q}$ the form $t^{2}-r^{2}-s^{2}$ represents every rational
number, so every rational $p\neq1$ occurs as the half spread of a cap, while
$p=1$ occurs for half turns. The causal meaning of the different ranges is
given in Section \ref{subsec:existence}.

\begin{example}
For $\rho=c\left(  A_{v}\right)  $ with $v=\left(  0,1,1\right)  $ and $Q=-2$,
the trace is $-5$, so
\[
p=\frac{3-\left(  -5\right)  }{4}=2=\frac{Q}{1+Q},\quad1-p=-1=\frac{1}%
{1+Q},\quad p\left(  1-p\right)  =-2=\frac{Q}{\left(  1+Q\right)  ^{2}},
\]
and $Q=p/\left(  1-p\right)  =-2$. The characteristic polynomial is $\left(
X-1\right)  \left(  X^{2}+6X+1\right)  $, since $1-2p=-3$.
\end{example}

\begin{definition}
For a cap $\rho=c\left(  A_{v}\right)  $ with $v$ non-null, or a half turn
$\rho=\rho_{\left[  v\right]  }$, the \textbf{spread} is
\[
s\left(  \rho\right)  \equiv s\left(  w,w\rho\right)
\]
for any non-null $w\perp v$.
\end{definition}

\begin{theorem}
[Spread of a rotation]The spread is well defined and independent of $w$, and
\[
s\left(  \rho\right)  =4p\left(  1-p\right)  \qquad\text{where}\qquad
p=p\left(  \rho\right)  .
\]

\end{theorem}

\begin{proof}
Let $\rho=c\left(  A_{v}\right)  $, $Q\equiv Q\left(  v\right)  $, and let $w$
be non-null with $\left\langle w,v\right\rangle =0$. Then $wA_{v}=v\times w$
and $wA_{v}^{2}=w\left(  v^{\dagger}v\right)  -Qw=-Qw$, so
\[
w\rho=\frac{\left(  1-Q\right)  w+2\left(  v\times w\right)  }{1+Q}.
\]
Since $\left\langle v\times w,w\right\rangle =0$ and $Q\left(  w\rho\right)
=Q\left(  w\right)  $,
\[
s\left(  w,w\rho\right)  =1-\frac{\left(  1-Q\right)  ^{2}}{\left(
1+Q\right)  ^{2}}=\frac{4Q}{\left(  1+Q\right)  ^{2}}=4p\left(  1-p\right)  .
\]
For a half turn, $w\rho=-w$ and the spread is $0=4\cdot1\cdot0$. Such a $w$
exists because the restriction of the dot product to $v^{\perp}$ is
non-degenerate for non-null $v$.
\end{proof}

The polynomial $S_{2}\left(  p\right)  =4p\left(  1-p\right)  $ is the second
spread polynomial of rational trigonometry \cite{WildbergerDP}. The parabolic
rotations have $p=0$ without being the identity: over $\mathbb{Q}$, the half
spread does not separate the identity from all its neighbours; the full
separation is achieved by the anchor.

\begin{example}
Continuing with $\rho=c\left(  A_{v}\right)  $, $v=\left(  0,1,1\right)  $,
take $w=\left(  1,1,-1\right)  $, with $\left\langle w,v\right\rangle =0$ and
$Q\left(  w\right)  =-1$. Then $w\rho=\left(  -7,-5,5\right)  $, of quadrance
$-1$, and $\left\langle w,w\rho\right\rangle =3$, so
\[
s\left(  \rho\right)  =s\left(  w,w\rho\right)  =1-\frac{9}{\left(  -1\right)
\left(  -1\right)  }=-8=4p\left(  1-p\right)  .
\]

\end{example}

\begin{theorem}
[Spread of normals]For non-null $v_{1},v_{2}$,
\[
p\left(  \sigma_{v_{1}}\sigma_{v_{2}}\right)  =s\left(  v_{1},v_{2}\right)  .
\]

\end{theorem}

\begin{proof}
Since $\operatorname*{tr}\left(  v^{\dagger}v\right)  =Q\left(  v\right)  $
and $\left(  v_{1}^{\dagger}v_{1}\right)  \left(  v_{2}^{\dagger}v_{2}\right)
=v_{1}^{\dagger}\left\langle v_{1},v_{2}\right\rangle v_{2}$ has trace
$\left\langle v_{1},v_{2}\right\rangle ^{2}$,
\[
\operatorname*{tr}\left(  \sigma_{v_{1}}\sigma_{v_{2}}\right)  =3-2-2+\frac
{4\left\langle v_{1},v_{2}\right\rangle ^{2}}{Q\left(  v_{1}\right)  Q\left(
v_{2}\right)  }=-1+4\left(  1-s\left(  v_{1},v_{2}\right)  \right)  ,
\]
so $p=\left(  3-\operatorname*{tr}\right)  /4=s\left(  v_{1},v_{2}\right)  $.
\end{proof}

\begin{example}
For $v_{1}=\left(  1,2,3\right)  $ and $v_{2}=\left(  2,-1,1\right)  $,
$s\left(  v_{1},v_{2}\right)  =1-1/\left(  \left(  -12\right)  \cdot2\right)
=25/24$, and the product computed earlier has trace $\left(  -19+6+6\right)
/6=-7/6$, giving $p=\frac{1}{4}\left(  3+7/6\right)  =25/24$.
\end{example}

\section{The anchor of a rotation}

\label{sec:anchorrot}

\begin{definition}
The \textbf{anchor} of a rotation $\rho$ with $p\left(  \rho\right)  \neq1$
is
\[
A\left(  \rho\right)  \equiv\left(  \rho-I\right)  \left(  \rho+I\right)
^{-1}.
\]

\end{definition}

By the characteristic polynomial of Section \ref{sec:halfspread}, $-1$ is an
eigenvalue of $\rho$ precisely when the quadratic factor vanishes at $X=-1$,
that is when $4\left(  1-p\right)  =0$. So $\det\left(  I+\rho\right)  \neq0$
precisely when $p\left(  \rho\right)  \neq1$, and the anchor is defined
exactly there.

\begin{theorem}
[Anchor of a rotation]For a rotation $\rho$ with $p\equiv p\left(
\rho\right)  \neq1$:

1. $A\left(  \rho\right)  $ lies in $so\left(  1,2\right)  $, so $A\left(
\rho\right)  =A_{w}$ for a unique vector $w$;

2. $c\left(  A\left(  \rho\right)  \right)  =\rho$ and $A\left(  c\left(
A\right)  \right)  =A$: the cap and the anchor are mutually inverse bijections
between $\left\{  A_{w}:Q\left(  w\right)  \neq-1\right\}  $ and $\left\{
\rho:p\left(  \rho\right)  \neq1\right\}  $;

3. $w\rho=w$;

4. $Q\left(  w\right)  =p/\left(  1-p\right)  $, the \textbf{half twist} of
$\rho$;

5. writing $\rho^{as}\equiv\frac{1}{2}\left(  \rho-\rho^{\dagger}\right)  $
for the adjoint-antisymmetric part,
\[
A\left(  \rho\right)  =\frac{2}{1+\operatorname*{tr}\rho}\rho^{as}.
\]

\end{theorem}

\begin{proof}
For 1, since $\rho^{\dagger}=\rho^{-1}$,
\[
A\left(  \rho\right)  ^{\dagger}=\left(  \rho^{-1}-I\right)  \left(  \rho
^{-1}+I\right)  ^{-1}=\left(  I-\rho\right)  \rho^{-1}\cdot\rho\left(
I+\rho\right)  ^{-1}=-A\left(  \rho\right)  .
\]
For 2, the two Cayley-type maps are mutually inverse wherever defined, and
part 4 of the theorem that caps are rotations shows the domains match:
$Q\left(  w\right)  =p/\left(  1-p\right)  =-1$ would force $0=-1$, so anchors
of rotations avoid the excluded quadric. For 5, writing $\rho=I+\frac{2}%
{1+Q}\left(  A_{w}+A_{w}^{2}\right)  $, the term $A_{w}^{2}=w^{\dagger}w-QI$
is self-adjoint, so
\[
\rho^{as}=\frac{2}{1+Q}A_{w},\qquad1+\operatorname*{tr}\rho=\frac{4}{1+Q},
\]
and dividing gives the formula; 3 and 4 follow from Section \ref{sec:cap} and
the half spread identities.
\end{proof}

Part 5 computes the anchor by adjoint-antisymmetrization and one division,
with no matrix inversion. Thus the anchor is recovered directly from the
rotation matrix.

\begin{example}
We recover the axis of $\rho=c\left(  A_{v}\right)  $, $v=\left(
0,1,1\right)  $, from $\rho$ alone. With $\operatorname*{tr}\rho=-5$ the
adjoint-antisymmetric part is
\[
\rho^{as}=\frac{1}{2}\left(  \rho-\rho^{\dagger}\right)  =\left(
\begin{array}
[c]{ccc}%
0 & -2 & 2\\
-2 & 0 & 0\\
2 & 0 & 0
\end{array}
\right)  ,
\]
and
\[
A\left(  \rho\right)  =\frac{2}{1+\operatorname*{tr}\rho}\rho^{as}=-\frac
{1}{2}\rho^{as}=\left(
\begin{array}
[c]{ccc}%
0 & 1 & -1\\
1 & 0 & 0\\
-1 & 0 & 0
\end{array}
\right)  =A_{\left(  0,1,1\right)  },
\]
so the anchor vector is $w=\left(  0,1,1\right)  $, with half twist $Q\left(
w\right)  =-2=p/\left(  1-p\right)  $.
\end{example}

\subsection{The anchor of a product of two reflections}

\begin{theorem}
[Anchor of two reflections]If $v_{1},v_{2}$ are non-null with $d\equiv
\left\langle v_{1},v_{2}\right\rangle \neq0$, then
\[
A\left(  \sigma_{v_{1}}\sigma_{v_{2}}\right)  =\frac{v_{1}^{\dagger}%
v_{2}-v_{2}^{\dagger}v_{1}}{\left\langle v_{1},v_{2}\right\rangle }=\frac
{1}{d}A_{v_{1}\times v_{2}},
\]
depending only on $\left[  v_{1}\right]  $ and $\left[  v_{2}\right]  $, with
quadrance $s/\left(  1-s\right)  $ where $s=s\left(  v_{1},v_{2}\right)  $.
\end{theorem}

\begin{proof}
Write $Q_{1}\equiv Q\left(  v_{1}\right)  $ and $Q_{2}\equiv Q\left(
v_{2}\right)  $. Expanding $\rho\equiv\sigma_{v_{1}}\sigma_{v_{2}}$, the terms
$v_{i}^{\dagger}v_{i}$ are self-adjoint, and the remaining term is $\frac
{4d}{Q_{1}Q_{2}}v_{1}^{\dagger}v_{2}$, so by part 2 of the corollary of
Section \ref{sec:anchors},
\[
\rho^{as}=\frac{2d}{Q_{1}Q_{2}}\left(  v_{1}^{\dagger}v_{2}-v_{2}^{\dagger
}v_{1}\right)  =\frac{2d}{Q_{1}Q_{2}}A_{v_{1}\times v_{2}},
\]
while by the spread of normals theorem $1+\operatorname*{tr}\rho=4\left(
1-s\right)  =\frac{4d^{2}}{Q_{1}Q_{2}}$. The formula follows from part 5
above, and the quadrance is $Q\left(  v_{1}\times v_{2}\right)  /d^{2}=\left(
Q_{1}Q_{2}-d^{2}\right)  /d^{2}=s/\left(  1-s\right)  $ by the Lagrange identity.
\end{proof}

\begin{example}
For $v_{1}=\left(  1,2,3\right)  $ and $v_{2}=\left(  2,-1,1\right)  $, we
have $d=1$ and $v_{1}\times v_{2}=\left(  -5,5,-5\right)  $. Hence
\[
A\left(  \sigma_{v_{1}}\sigma_{v_{2}}\right)  =A_{\left(  -5,5,-5\right)  }.
\]
The anchor line is $\left[  \left(  1,-1,1\right)  \right]  $, and
\[
\frac{Q\left(  -5,5,-5\right)  }{d^{2}} =-25 =\frac{s}{1-s}, \qquad
s=\frac{25}{24}.
\]

\end{example}

\subsection{Proof of the two reflections theorem}

\label{subsec:tworeflproof}

We now prove the two reflections theorem of Section \ref{sec:reflections}, in
the following sharper form: if $\rho\neq I$, the first mirror line may be
chosen freely among the non-null lines perpendicular to the anchor vector of
$\rho$, or to the axis of $\rho$ when $\rho$ is a half turn, and the second
mirror line is then determined.

\begin{proof}
The identity is $\sigma_{v}\sigma_{v}$ for any non-null $v$. In every case the
second mirror is determined by the first, since $\sigma_{v_{1}}\sigma_{v_{2}%
}=\rho$ forces $\sigma_{v_{2}}=\sigma_{v_{1}}\rho$, and a reflection
determines its line by part 2 of the reflections theorem.

If $p\left(  \rho\right)  =1$, then $\rho$ is a half turn $\rho_{\left[
v\right]  }$ by the half turn lemma of Section \ref{sec:halfspread}; choose
any non-null $v_{1}$ in the plane $v^{\perp}$, and let $v_{2}$ span the line
of $v^{\perp}$ perpendicular to $v_{1}$. The restriction of the dot product to
$v^{\perp}$ is non-degenerate, so $v_{2}$ is non-null: otherwise it would be
perpendicular to all of $v^{\perp}$. Now $\sigma_{v_{1}}\sigma_{v_{2}}$
negates $v_{1}$ and $v_{2}$, hence every vector of $v^{\perp}$, and fixes $v$,
which is perpendicular to both mirrors; by the uniqueness in the half turns
theorem it equals $\rho_{\left[  v\right]  }$.

If $p\left(  \rho\right)  \neq1$, then $\rho=c\left(  A_{w}\right)  $ with
$Q\equiv Q\left(  w\right)  \neq-1$ and $w\neq0$. Choose any non-null $v_{1}$
with $\left\langle v_{1},w\right\rangle =0$, and set
\[
v_{2}\equiv v_{1}\left(  I+A_{w}\right)  =v_{1}+w\times v_{1}.
\]
Then $\left\langle v_{1},v_{2}\right\rangle =Q\left(  v_{1}\right)  \neq0$
since $w\times v_{1}\perp v_{1}$; and $Q\left(  v_{2}\right)  =Q\left(
v_{1}\right)  +Q\left(  w\times v_{1}\right)  =Q\left(  v_{1}\right)  \left(
1+Q\right)  \neq0$ by the Lagrange identity, so $v_{2}$ is non-null; and
\[
v_{1}\times v_{2}=v_{1}\times\left(  w\times v_{1}\right)  =Q\left(
v_{1}\right)  w-\left\langle v_{1},w\right\rangle v_{1}=Q\left(  v_{1}\right)
w
\]
by the vector triple product identity. Hence by the anchor of two reflections
theorem $A\left(  \sigma_{v_{1}}\sigma_{v_{2}}\right)  =\frac{1}{Q\left(
v_{1}\right)  }A_{Q\left(  v_{1}\right)  w}=A_{w}$, and since the anchor is a
complete invariant, $\sigma_{v_{1}}\sigma_{v_{2}}=\rho$.
\end{proof}

When $w$ is null, the plane $w^{\perp}$ is degenerate and contains $w$. The
factorization still exists, but its perpendicularity geometry is degenerate.

\begin{example}
Factor $\rho=c\left(  A_{w}\right)  $ with $w=\left(  0,1,1\right)  $ into two
reflections. Choose $v_{1}=\left(  1,1,-1\right)  $ perpendicular to $w$, and
set
\[
v_{2}\equiv v_{1}+w\times v_{1}=\left(  1,1,-1\right)  +\left(  2,1,-1\right)
=\left(  3,2,-2\right)  ,
\]
non-null with $Q\left(  v_{2}\right)  =1=Q\left(  v_{1}\right)  \left(
1+Q\left(  w\right)  \right)  $. Then $\left\langle v_{1},v_{2}\right\rangle
=-1$ and $v_{1}\times v_{2}=\left(  0,-1,-1\right)  =Q\left(  v_{1}\right)
w$, so $\sigma_{v_{1}}\sigma_{v_{2}}$ has anchor vector $w$ and equals $\rho$.
\end{example}

\section{Algebraic orientation}

\label{sec:orientation}

A rotation and its inverse have the same axis and half spread. Their anchors
have opposite signs:
\[
A\left(  \rho^{-1}\right)  =-A\left(  \rho\right)  .
\]
For timelike axes this sign has the usual orientation interpretation. For
spacelike and null axes the Lorentz metric changes the picture.

\begin{theorem}
[Orientation determinant]Let $\rho=c\left(  A_{v}\right)  $ with $Q=Q\left(
v\right)  \neq-1$, and let $w\perp v$. Then
\[
\det\left(
\begin{array}
[c]{c}%
v\\
w\\
w\rho
\end{array}
\right)  = -\frac{2Q}{1+Q}Q\left(  w\right)  .
\]

\end{theorem}

\begin{proof}
For $w\perp v$,
\[
w\rho= \frac{\left(  1-Q\right)  w+2\left(  v\times w\right)  } {1+Q}.
\]
The term proportional to $w$ repeats the second row and contributes zero to
the determinant. Hence, cycling the rows and using the scalar triple product
identity,
\[
\det\left(
\begin{array}
[c]{c}%
v\\
w\\
w\rho
\end{array}
\right)  = \frac{2}{1+Q} \det\left(
\begin{array}
[c]{c}%
v\\
w\\
v\times w
\end{array}
\right)  = -\frac{2}{1+Q}Q\left(  v\times w\right)  .
\]
Since $\left\langle v,w\right\rangle =0$, Lagrange's identity gives $Q\left(
v\times w\right)  =Q\left(  v\right)  Q\left(  w\right)  $.
\end{proof}

\begin{corollary}
[Timelike orientation]Over an ordered field, let $v$ be timelike and $w\neq0$
with $w\perp v$. Then
\[
\det\left(
\begin{array}
[c]{c}%
v\\
w\\
w\rho
\end{array}
\right)  >0
\]
for $\rho=c\left(  A_{v}\right)  $.
\end{corollary}

\begin{proof}
Here $Q\left(  v\right)  >0$, so $1+Q\left(  v\right)  >0$, while the
restriction of the form to $v^{\perp}$ is negative definite, so $Q\left(
w\right)  <0$. Hence $-\frac{2Q\left(  v\right)  }{1+Q\left(  v\right)
}Q\left(  w\right)  >0$.
\end{proof}

Thus, once the cross-product convention and ambient orientation have been
fixed, the sense of an ordinary spatial rotation is detected by the sign of
one determinant.

For a spacelike axis, $v^{\perp}$ has signature $\left(  1,1\right)  $. The
same determinant can therefore have either sign, according to the causal type
of $w$. There is no single Euclidean right-hand test for a boost. For a null
axis, $Q(v)=0$ and the determinant vanishes identically. The two inverse
parabolic transformations are still distinguished by the full anchors $A_{v}$
and $A_{-v}$, but not by this metrical determinant.

\begin{example}
For the boost with anchor $v=\left(  0,0,1/3\right)  $, take first $w=\left(
1,0,0\right)  $. The determinant is $1/4$. For $w=\left(  0,1,0\right)  $ it
is $-1/4$. The sign change reflects the indefinite metric on the plane
perpendicular to the fixed spacelike axis.
\end{example}

The invariant sign choice is therefore best attached to the anchor ray rather
than described as a universal right-hand rule; we return to this in Section
\ref{subsec:spin}.

\section{The anchor product}

\label{sec:product}

Rotations compose; we compute the composition on anchors. Rotations act on row
vectors, so $\rho_{1}\rho_{2}$ denotes the matrix product, performing
$\rho_{1}$ first.

\begin{definition}
For vectors $v,u$ with $\left\langle v,u\right\rangle \neq1$, the
\textbf{anchor product} is
\[
v\otimes u\equiv\frac{v+u-v\times u}{1-\left\langle v,u\right\rangle },
\]
and correspondingly for anchors, using the anchor form of Section
\ref{sec:anchors},
\[
A\otimes B\equiv\frac{A+B+\left(  AB-BA\right)  }{1-A\cdot B},
\]
so that $A_{v}\otimes A_{u}=A_{v\otimes u}$, by part 2 of the corollary of
Section \ref{sec:anchors}.
\end{definition}

\begin{lemma}
[Quadrance of an anchor product]For any vectors $v$ and $u$,
\[
\left(  1-\left\langle v,u\right\rangle \right)  ^{2}+Q\left(  v+u-v\times
u\right)  =\left(  1+Q\left(  v\right)  \right)  \left(  1+Q\left(  u\right)
\right)  .
\]
Consequently if $\left\langle v,u\right\rangle \neq1$ then $1+Q\left(
v\otimes u\right)  =\frac{\left(  1+Q\left(  v\right)  \right)  \left(
1+Q\left(  u\right)  \right)  }{\left(  1-\left\langle v,u\right\rangle
\right)  ^{2}}$.
\end{lemma}

\begin{proof}
Write $d\equiv\left\langle v,u\right\rangle $. Since $v\times u$ is
perpendicular to $v$ and $u$,
\[
Q\left(  v+u-v\times u\right)  =Q\left(  v\right)  +Q\left(  u\right)
+2d+Q\left(  v\times u\right)  =Q\left(  v\right)  +Q\left(  u\right)
+2d+Q\left(  v\right)  Q\left(  u\right)  -d^{2}%
\]
by the Lagrange identity, and adding $\left(  1-d\right)  ^{2}=1-2d+d^{2}$
gives $1+Q\left(  v\right)  +Q\left(  u\right)  +Q\left(  v\right)  Q\left(
u\right)  $.
\end{proof}

So if the caps of $A_{v}$ and $A_{u}$ are defined and $\left\langle
v,u\right\rangle \neq1$, the cap of $A_{v\otimes u}$ is also defined.

\begin{theorem}
[Composition]If $Q\left(  v\right)  \neq-1$, $Q\left(  u\right)  \neq-1$ and
$\left\langle v,u\right\rangle \neq1$, then
\[
c\left(  A_{v}\right)  c\left(  A_{u}\right)  =c\left(  A_{v\otimes u}\right)
.
\]

\end{theorem}

\begin{proof}
Write $\rho_{1}\equiv c\left(  A_{v}\right)  $, $\rho_{2}\equiv c\left(
A_{u}\right)  $, $d\equiv\left\langle v,u\right\rangle $ and $m\equiv v\times
u$. We first treat the case where $m$ is non-null, using reflections, and then
use the vanishing lemma for the general case.

Suppose $Q\left(  m\right)  \neq0$, and set
\[
a\equiv m\left(  I-A_{v}\right)  =m-v\times m,\qquad b\equiv m\left(
I+A_{u}\right)  =m+u\times m.
\]
Since $m\perp v$ and $m\perp u$, the construction of Section
\ref{subsec:tworeflproof}, applied to $\rho_{1}^{-1}=c\left(  A_{-v}\right)  $
with first mirror $m$, gives $\sigma_{m}\sigma_{a}=\rho_{1}^{-1}$, that is
$\rho_{1}=\sigma_{a}\sigma_{m}$; applied to $\rho_{2}$ with first mirror $m$
it gives $\rho_{2}=\sigma_{m}\sigma_{b}$. (The mirrors are non-null: by the
Lagrange identity $Q\left(  a\right)  =Q\left(  m\right)  \left(  1+Q\left(
v\right)  \right)  $ and $Q\left(  b\right)  =Q\left(  m\right)  \left(
1+Q\left(  u\right)  \right)  $, all factors non-zero.) The shared middle
mirror cancels:
\[
\rho_{1}\rho_{2}=\sigma_{a}\sigma_{m}\sigma_{m}\sigma_{b}=\sigma_{a}\sigma
_{b}.
\]
By Binet--Cauchy, using $\left\langle v,m\right\rangle =\left\langle
u,m\right\rangle =0$,
\[
\left\langle a,b\right\rangle =Q\left(  m\right)  -\left\langle v\times
m,u\times m\right\rangle =Q\left(  m\right)  -dQ\left(  m\right)  =\left(
1-d\right)  Q\left(  m\right)  \neq0,
\]
so the anchor of two reflections theorem applies. By the vector triple product
identity, $m\times\left(  u\times m\right)  =Q\left(  m\right)  u$ and
$m\times\left(  v\times m\right)  =Q\left(  m\right)  v$, while
\[
\left(  v\times m\right)  \times\left(  u\times m\right)  =\left\langle
v\times m,m\right\rangle u-\left\langle v\times m,u\right\rangle
m=-\left\langle v\times m,u\right\rangle m=Q\left(  m\right)  m,
\]
since by the scalar triple product identity $\left\langle v\times
m,u\right\rangle =-\det\left(  v,m,u\right)  =\det\left(  v,u,m\right)
=-\left\langle v\times u,m\right\rangle =-Q\left(  m\right)  $. Hence
\[
a\times b=Q\left(  m\right)  u+Q\left(  m\right)  v-Q\left(  m\right)
m=Q\left(  m\right)  \left(  v+u-v\times u\right)  ,
\]
and therefore
\[
A\left(  \rho_{1}\rho_{2}\right)  =\frac{1}{\left\langle a,b\right\rangle
}A_{a\times b}=A_{\frac{v+u-v\times u}{1-d}}=A_{v\otimes u}.
\]
Since the anchor is a complete invariant, $\rho_{1}\rho_{2}=c\left(
A_{v\otimes u}\right)  $.

For the general case write $n\equiv v+u-v\times u$, so that $v\otimes
u=\frac{1}{1-d}n$. By quadratic reduction and the lemma,
\[
\left(  1+Q\left(  v\right)  \right)  \left(  1+Q\left(  u\right)  \right)
c\left(  A_{v\otimes u}\right)  =\left(  1+Q\left(  v\right)  \right)  \left(
1+Q\left(  u\right)  \right)  I+2\left(  \left(  1-d\right)  A_{n}+A_{n}%
^{2}\right)  ,
\]
while
\[
\left(  1+Q\left(  v\right)  \right)  \left(  1+Q\left(  u\right)  \right)
c\left(  A_{v}\right)  c\left(  A_{u}\right)  =\left(  \left(  1+Q\left(
v\right)  \right)  I+2\left(  A_{v}+A_{v}^{2}\right)  \right)  \left(  \left(
1+Q\left(  u\right)  \right)  I+2\left(  A_{u}+A_{u}^{2}\right)  \right)  .
\]
The difference $P$ of the two right hand sides is a matrix of polynomials with
integer coefficients in the six coordinates of $v$ and $u$, and the theorem
asserts precisely that $P=0$. By the first part of the proof, $P$ vanishes at
every rational point where
\[
h\equiv Q\left(  v\times u\right)  \left(  1-d\right)  \left(  1+Q\left(
v\right)  \right)  \left(  1+Q\left(  u\right)  \right)
\]
does not vanish, and $h$ is not the zero polynomial. By the vanishing lemma of
Section \ref{sec:vector}, $P$ is the zero polynomial, so $P=0$ over every field.
\end{proof}

The anchor product carries $-v\times u$, as in the Euclidean theory, because
both theories compose matrices acting on row vectors, first factor first. The
same formula with $+v\times u$ is the \textbf{opposite product} $v\otimes
^{op}u=u\otimes v$, composing in reverse order.

\begin{example}
Let $v=\left(  2,1,0\right)  $, $u=\left(  1,0,2\right)  $, so $Q\left(
v\right)  =3$, $Q\left(  u\right)  =-3$, $d=2$, $v\times u=\left(
-2,-4,-1\right)  $. Then
\[
v\otimes u=\frac{\left(  3,1,2\right)  -\left(  -2,-4,-1\right)  }%
{1-2}=\left(  -5,-5,-3\right)  ,
\]
so the product of the rotations with anchor vectors $\left(  2,1,0\right)  $,
$\left(  1,0,2\right)  $, of half spreads $3/4$ and $3/2$, is the rotation
with anchor vector $\left(  -5,-5,-3\right)  $, of half spread $9/8$. As the
lemma predicts, $\left(  1-d\right)  ^{2}\left(  1+Q\left(  -5,-5,-3\right)
\right)  =1\cdot\left(  -8\right)  =\left(  1+3\right)  \left(  1-3\right)  $.
\end{example}

\begin{corollary}
[Half turn criterion]For $Q\left(  v\right)  ,Q\left(  u\right)  \neq-1$, the
product $c\left(  A_{v}\right)  c\left(  A_{u}\right)  $ is a half turn
precisely when $\left\langle v,u\right\rangle =1$, and in that case it is the
half turn about $\left[  v+u-v\times u\right]  $.
\end{corollary}

\begin{proof}
If $\left\langle v,u\right\rangle \neq1$ the product is a cap by the
composition theorem, so $-1$ is not an eigenvalue, while every half turn
negates a non-zero plane; so the product is not a half turn. If $d\equiv
\left\langle v,u\right\rangle =1$, write $n\equiv v+u-v\times u$. The lemma
gives $Q\left(  n\right)  =\left(  1+Q\left(  v\right)  \right)  \left(
1+Q\left(  u\right)  \right)  \neq0$, and the polynomial identity $P=0$ from
the proof of the composition theorem, divided by this quantity, reads
\[
c\left(  A_{v}\right)  c\left(  A_{u}\right)  =I+\frac{2A_{n}^{2}}{Q\left(
n\right)  }=-I+\frac{2}{Q\left(  n\right)  }n^{\dagger}n=\rho_{\left[
n\right]  },
\]
using $A_{n}^{2}=n^{\dagger}n-Q\left(  n\right)  I$.
\end{proof}

\begin{example}
The spatial quarter turn $c\left(  A_{\left(  1,0,0\right)  }\right)  $ has
$\left\langle \left(  1,0,0\right)  ,\left(  1,0,0\right)  \right\rangle =1$,
so its square is a half turn:
\[
c\left(  A_{\left(  1,0,0\right)  }\right)  ^{2}=\left(
\begin{array}
[c]{ccc}%
1 & 0 & 0\\
0 & 0 & 1\\
0 & -1 & 0
\end{array}
\right)  ^{2}=\left(
\begin{array}
[c]{ccc}%
1 & 0 & 0\\
0 & -1 & 0\\
0 & 0 & -1
\end{array}
\right)  =\rho_{\left[  \left(  1,0,0\right)  \right]  },
\]
the half turn about the time axis, in agreement with $n=\left(  2,0,0\right)
$.
\end{example}

\begin{corollary}
[Tangent addition]For a fixed non-null vector $a$ with $Q\equiv Q\left(
a\right)  $, the caps $c\left(  xA_{a}\right)  $ compose by
\[
c\left(  xA_{a}\right)  c\left(  yA_{a}\right)  =c\left(  zA_{a}\right)
,\qquad z=\frac{x+y}{1-Qxy},
\]
whenever the caps on the left are defined and $Qxy\neq1$: the one-parameter
family through a given rotation composes by the rational addition law with
modulus $Q$.
\end{corollary}

\begin{proof}
For $v=xa$ and $u=ya$ we have $v\times u=0$ and $\left\langle v,u\right\rangle
=Qxy$, so $v\otimes u=\frac{x+y}{1-Qxy}a$.
\end{proof}

\begin{example}
Take $a=\left(  1,0,0\right)  $, $Q\left(  a\right)  =1$. The cap
\[
c\left(  \tfrac{1}{3}A_{a}\right)  =\left(
\begin{array}
[c]{ccc}%
1 & 0 & 0\\
0 & 4/5 & 3/5\\
0 & -3/5 & 4/5
\end{array}
\right)
\]
is the $3,4,5$ spatial rotation. Composed with itself, $z=\frac{1/3+1/3}%
{1-\left(  1/3\right)  \left(  1/3\right)  }=3/4$, so
\[
c\left(  \tfrac{1}{3}A_{a}\right)  c\left(  \tfrac{1}{3}A_{a}\right)
=c\left(  \tfrac{3}{4}A_{a}\right)  =\left(
\begin{array}
[c]{ccc}%
1 & 0 & 0\\
0 & 7/25 & 24/25\\
0 & -24/25 & 7/25
\end{array}
\right)  ,
\]
the $7,24,25$ rotation. For a timelike axis the tangent addition law is the
ordinary circular one.
\end{example}

\begin{corollary}
[Collinear boost anchors]Let $e$ be spacelike with $Q\left(  e\right)  =-1$.
For anchor vectors $a e$ and $b e$,
\[
\left(  a e\right)  \otimes\left(  b e\right)  =\frac{a+b}{1+ab}\,e
\]
whenever $ab\neq-1$.
\end{corollary}

\begin{proof}
The cross product vanishes for parallel vectors and $\left\langle
ae,be\right\rangle =-ab$.
\end{proof}

The parameters $a$ and $b$ are half-rapidity parameters, not physical
velocities. Over $\mathbb{R}$ put
\[
\beta(a)\equiv\frac{2a}{1+a^{2}}.
\]
Then direct substitution gives
\[
\beta\left(  \frac{a+b}{1+ab}\right)  =\frac{\beta(a)+\beta(b)} {1+\beta
(a)\beta(b)}.
\]
Thus the Einstein velocity addition law \cite{Einstein} is a consequence of
the anchor composition law.

\begin{example}
The boost of Section \ref{sec:cap} has anchor parameter $a=1/3$, so its
physical velocity is
\[
\beta=\frac{2/3}{1+1/9}=\frac{3}{5}.
\]
Composing this boost with itself gives anchor parameter
\[
a_{12}=\frac{1/3+1/3}{1+1/9}=\frac{3}{5},
\]
and hence physical velocity
\[
\beta_{12} =\frac{2\left(  3/5\right)  }{1+9/25} =\frac{15}{17}.
\]
Equivalently,
\[
\frac{3/5+3/5}{1+9/25}=\frac{15}{17}.
\]

\end{example}

\begin{example}
[Two non-collinear boosts]Let
\[
v=\left(  0,0,\frac{1}{3}\right)  , \qquad u=\left(  0,\frac{1}{3},0\right)
.
\]
These are anchors of boosts in two perpendicular spatial directions; anchors
of pure boosts relative to the time axis $\left(  1,0,0\right)  $ have first
coordinate $0$. Since $\left\langle v,u\right\rangle =0$ and
\[
v\times u=\left(  \frac{1}{9},0,0\right)  ,
\]
their product has anchor
\[
v\otimes u =\left(  -\frac{1}{9},\frac{1}{3},\frac{1}{3}\right)  .
\]
Reversing the order gives
\[
u\otimes v =\left(  \frac{1}{9},\frac{1}{3},\frac{1}{3}\right)  .
\]
The time component, produced entirely by the cross product, is absent from
both factors and changes sign when the boosts are reversed. This is the
algebraic source of the Thomas--Wigner rotation for non-collinear boosts.
\end{example}

\begin{theorem}
[Conditional associativity]The anchor product is associative wherever all
products occurring are defined: if $v\otimes u$, $\left(  v\otimes u\right)
\otimes w$, $u\otimes w$ and $v\otimes\left(  u\otimes w\right)  $ all exist,
and the caps of $A_{v}$, $A_{u}$ and $A_{w}$ are defined, then
\[
\left(  v\otimes u\right)  \otimes w=v\otimes\left(  u\otimes w\right)  .
\]
It is genuinely partial: one side may exist while the other does not.
\end{theorem}

\begin{proof}
When all four products exist, both sides are anchor vectors of the single
rotation $c\left(  A_{v}\right)  c\left(  A_{u}\right)  c\left(  A_{w}\right)
$ by the composition theorem, and anchors are unique. Partiality is shown by
the following example.
\end{proof}

\begin{example}
Let $v=\left(  2,0,0\right)  $, $u=\left(  1,2,3\right)  $, $u^{\prime
}=\left(  2,-1,1\right)  $. The right grouping cannot form: $\left\langle
u,u^{\prime}\right\rangle =1$, so $c\left(  A_{u}\right)  c\left(
A_{u^{\prime}}\right)  $ is a half turn and $u\otimes u^{\prime}$ does not
exist. The left grouping forms: $\left\langle v,u\right\rangle =2$ gives
$v\otimes u=\left(  -3,-8,1\right)  $, and $\left\langle v\otimes u,u^{\prime
}\right\rangle =-15\neq1$, so $\left(  v\otimes u\right)  \otimes u^{\prime}$
is defined. One association exists while the other does not.
\end{example}

\section{Four breakdowns of the affine theory}

\label{sec:breakdowns}

The dictionary between rotations and anchors is complete except at four points.

\textbf{First breakdown: half turns have no anchors.} The cap misses the
rotations with $p=1$, a family parametrized by the non-null lines of
$\mathbb{F}^{3}$---a projective plane with its null conic removed, and over
$\mathbb{Q}$ that conic is present.

\textbf{Second breakdown: the anchor product has a forbidden locus.} The
product $v\otimes u$ fails precisely when $\left\langle v,u\right\rangle =1$,
and by the half turn criterion the composed rotation is a half turn, so there
is no anchor for the product to be.

\begin{example}
Return to $v_{1}=\left(  1,2,3\right)  $, $v_{2}=\left(  2,-1,1\right)  $,
whose dot product is $1$. The rotations $c\left(  A_{v_{1}}\right)  $,
$c\left(  A_{v_{2}}\right)  $ have half spreads $12/11$ and $2/3$, yet the
numerator of the anchor product survives the death of its denominator:
\[
v_{1}+v_{2}-v_{1}\times v_{2}=\left(  3,1,4\right)  -\left(  -5,5,-5\right)
=\left(  8,-4,9\right)  ,
\]
and indeed
\[
c\left(  A_{v_{1}}\right)  c\left(  A_{v_{2}}\right)  =\frac{1}{33}\left(
\begin{array}
[c]{ccc}%
-161 & 64 & -144\\
-64 & -1 & -72\\
144 & -72 & 129
\end{array}
\right)  =\rho_{\left[  \left(  8,-4,9\right)  \right]  },
\]
the half turn about $\left(  8,-4,9\right)  $, of trace $-1$. The quadrance of
an anchor product lemma confirms the product:
\[
\left(  1-12\right)  \left(  1+2\right)  =-33 =0^{2}+Q\left(  8,-4,9\right)
.
\]

\end{example}

The repair: introduce $x$ and consider $c\left(  \frac{1}{x}A\right)  $ as a
matrix of rational functions of $x$, defined at $x=0$ where it equals the half
turn. The pair $\left(  x:v\right)  $ parametrizes uniformly what the anchor
vector $\frac{1}{x}v$ parametrizes only for $x\neq0$, and the half turn is an
\textbf{anchor at infinity}.

\textbf{Third breakdown: associativity is conditional.} The group $SO\left(
1,2\right)  $ is associative; the defect belongs to the parametrization.

\textbf{Fourth breakdown: an excluded quadric of anchors.} The anchors with
$Q\left(  v\right)  =-1$ have no cap and correspond to no rotation; over
$\mathbb{Q}$ they form a non-empty quadric containing every unit spacelike
direction. In the Euclidean theory this breakdown is invisible over
$\mathbb{Q}$ and appears only over finite fields; here it is rational, and it
is why the boost of Section \ref{sec:cap} is anchored at $\frac{1}{3}\left(
0,0,1\right)  $ rather than $\left(  0,0,1\right)  $.

The four breakdowns share a single cause and a single cure. The anchor vector
$v$ is the affine chart $x=1$ of a projective object, the proportion $\left(
x:v\right)  $; the half turns are its points at infinity; the forbidden locus
is where a product lands at infinity; conditional associativity is what
associativity looks like through a chart that cannot see infinity; and the
excluded quadric is the affine trace of a projective quadric of proportions
corresponding to no rotation. In the next section we abandon the chart.

\section{Dihedrons, matrices and the projective rotation group}

\label{sec:projective}

The affine anchor is one chart of a projective object. In the Minkowski case
the projective algebra is especially simple: it is the full algebra of
$2\times2$ matrices over the ground field.

\begin{definition}
A \textbf{dihedron} over $\mathbb{F}$ is a vector
\[
\alpha=\left(  x,v\right)  =\left(  x,t,r,s\right)  \in\mathbb{F}^{4},
\]
with \textbf{scalar part} $x$ and \textbf{vector part} $v$; we identify a
vector $w\in\mathbb{F}^{3}$ with the pure dihedron $\left(  0,w\right)  $ and
a scalar $x$ with $\left(  x,0\right)  $. Its \textbf{matrix} is
\[
\mu\left(  \alpha\right)  \equiv\left(
\begin{array}
[c]{cc}%
x+s & r-t\\
r+t & x-s
\end{array}
\right)  .
\]
Its \textbf{conjugate} is
\[
\overline{\alpha}\equiv\left(  x,-t,-r,-s\right)  ,
\]
and its \textbf{quadrance} is
\[
N\left(  \alpha\right)  \equiv x^{2}+t^{2}-r^{2}-s^{2}=x^{2}+Q\left(
v\right)  .
\]

\end{definition}

Thus
\[
\operatorname*{tr}\mu\left(  \alpha\right)  =2x, \qquad\det\mu\left(
\alpha\right)  =N\left(  \alpha\right)  .
\]
A dihedron is \textbf{null} precisely when its matrix is singular.

Write $\mathbf{i}\equiv\left(  0,1,0,0\right)  $, $\mathbf{j}\equiv\left(
0,0,1,0\right)  $, $\mathbf{k}\equiv\left(  0,0,0,1\right)  $, so that
$\left(  x,t,r,s\right)  =x+t\mathbf{i}+r\mathbf{j}+s\mathbf{k}$, and
\[
J\equiv\mu\left(  \mathbf{i}\right)  =\left(
\begin{array}
[c]{cc}%
0 & -1\\
1 & 0
\end{array}
\right)  ,\qquad K\equiv\mu\left(  \mathbf{j}\right)  =\left(
\begin{array}
[c]{cc}%
0 & 1\\
1 & 0
\end{array}
\right)  ,\qquad D\equiv\mu\left(  \mathbf{k}\right)  =\left(
\begin{array}
[c]{cc}%
1 & 0\\
0 & -1
\end{array}
\right)  .
\]

\begin{theorem}
[Dihedron matrix algebra]The map
\[
\mu:\mathbb{F}^{4}\longrightarrow M_{2}\left(  \mathbb{F}\right)
\]
is a linear bijection. Pulling matrix multiplication back through $\mu$ gives
the product
\[
\left(  x,v\right)  \otimes\left(  y,u\right)  =\left(  xy-\left\langle
v,u\right\rangle , xu+yv-v\times u\right)  ,
\]
determined by bilinearity and the table
\[
\mathbf{i}\otimes\mathbf{i}=-1,\qquad\mathbf{j}\otimes\mathbf{j}%
=\mathbf{k}\otimes\mathbf{k}=1,\qquad\mathbf{j}\otimes\mathbf{i}%
=\mathbf{k},\quad\mathbf{j}\otimes\mathbf{k}=\mathbf{i},\quad\mathbf{i}%
\otimes\mathbf{k}=\mathbf{j},
\]
with $\mathbf{i}\otimes\mathbf{j}=-\mathbf{k}$, $\mathbf{k}\otimes
\mathbf{j}=-\mathbf{i}$, $\mathbf{k}\otimes\mathbf{i}=-\mathbf{j}$. With this
product:
\[
\mu\left(  \alpha\otimes\beta\right)  =\mu\left(  \alpha\right)  \mu\left(
\beta\right)  , \qquad\mu\left(  \overline{\alpha}\right)
=\operatorname*{adj}\mu\left(  \alpha\right)  , \qquad\alpha\otimes
\overline{\alpha} =\overline{\alpha}\otimes\alpha=N\left(  \alpha\right)  ,
\]
and
\[
N\left(  \alpha\otimes\beta\right)  =N\left(  \alpha\right)  N\left(
\beta\right)  .
\]
Consequently the product is associative, and a dihedron is invertible
precisely when it is non-null, with
\[
\alpha^{-1}=\frac{\overline{\alpha}}{N\left(  \alpha\right)  }.
\]

\end{theorem}

\begin{proof}
The four matrix entries $x+s$, $x-s$, $r+t$, $r-t$ are independent linear
forms in $x,t,r,s$ since the characteristic is not two, so $\mu$ is a linear
bijection. Both the product formula and matrix multiplication are bilinear and
have $1=\left(  1,0\right)  $ as identity, so it suffices to compare them on
pure basis elements. The matrices satisfy $J^{2}=-I$, $K^{2}=D^{2}=I$, and
\[
KJ=\left(
\begin{array}
[c]{cc}%
1 & 0\\
0 & -1
\end{array}
\right)  =D,\qquad KD=\left(
\begin{array}
[c]{cc}%
0 & -1\\
1 & 0
\end{array}
\right)  =J,\qquad JD=\left(
\begin{array}
[c]{cc}%
0 & 1\\
1 & 0
\end{array}
\right)  =K,
\]
with $JK=-D$, $DK=-J$, $DJ=-K$. On the other side, for pure dihedrons the
product formula gives $\left(  0,v\right)  \otimes\left(  0,u\right)  =\left(
-\left\langle v,u\right\rangle ,-v\times u\right)  $; with the basis vectors
$e_{1},e_{2},e_{3}$ of $\mathbb{F}^{3}$ one has $\left\langle e_{1}%
,e_{1}\right\rangle =1$, $\left\langle e_{2},e_{2}\right\rangle =\left\langle
e_{3},e_{3}\right\rangle =-1$, and $e_{1}\times e_{2}=e_{3}$, $e_{2}\times
e_{3}=e_{1}$, $e_{3}\times e_{1}=-e_{2}$, which yields exactly the table. So
$\mu$ is multiplicative. The adjugate of $\mu\left(  \alpha\right)  $,
obtained by swapping the diagonal entries and negating the others, is $\left(
\begin{array}
[c]{cc}%
x-s & t-r\\
-r-t & x+s
\end{array}
\right)  =\mu\left(  \overline{\alpha}\right)  $. The remaining statements are
the corresponding facts $M\operatorname*{adj}M=\left(  \det M\right)  I$ and
$\det\left(  MM^{\prime}\right)  =\det M\det M^{\prime}$ for $2\times2$
matrices, together with associativity of matrix multiplication.
\end{proof}

In coordinates, if $\alpha=\left(  x_{1},t_{1},r_{1},s_{1}\right)  $ and
$\beta=\left(  x_{2},t_{2},r_{2},s_{2}\right)  $, then $\alpha\otimes
\beta=\left(  x,t,r,s\right)  $ with
\begin{align*}
x  &  =x_{1}x_{2}-t_{1}t_{2}+r_{1}r_{2}+s_{1}s_{2},\\
t  &  =x_{1}t_{2}+x_{2}t_{1}+r_{1}s_{2}-r_{2}s_{1},\\
r  &  =x_{1}r_{2}+x_{2}r_{1}+t_{1}s_{2}-s_{1}t_{2},\\
s  &  =x_{1}s_{2}+x_{2}s_{1}+t_{2}r_{1}-t_{1}r_{2}.
\end{align*}

\begin{remark}
The dihedron algebra is the split quaternion algebra, also called the
coquaternion algebra of Cockle \cite{Cockle}, introduced six years after
Hamilton's quaternions \cite{Hamilton}. Our multiplication order is the one
natural for row vectors acted on from the right. The opposite convention gives
the usual Cockle product, and the opposite product $\otimes^{op}$ of Section
\ref{sec:product}. The Euclidean quaternion with coordinates $\left(
x,t,r,s\right)  $ has, in the matrix model of \cite{WildbergerEuclidean}, the
matrix $\mu\left(  x,t,\iota r,\iota s\right)  $ with $\iota^{2}=-1$: the two
algebras are two $\mathbb{F}$-forms of $M_{2}\left(  \mathbb{F}\left[
\iota\right]  \right)  $.
\end{remark}

\subsection{Projective proportions}

\label{subsec:proportions}

A \textbf{proportion} is a non-zero dihedron up to multiplication by a
non-zero scalar:
\[
\left(  x:v\right)  =\left(  x:t:r:s\right)  .
\]
It is non-null when
\[
N\left(  x,v\right)  =x^{2}+Q\left(  v\right)  =x^{2}+t^{2}-r^{2}-s^{2}
\]
is non-zero.

For a non-null proportion define
\[
\rho\left(  x:v\right)  \equiv I+\frac{2\left(  xA_{v}+A_{v}^{2}\right)  }
{x^{2}+Q\left(  v\right)  }.
\]
This is unchanged by rescaling the representative. On the chart $x\neq0$,
\[
\rho\left(  x:v\right)  =c\left(  A_{v/x}\right)  .
\]
At infinity, when $x=0$ and $v$ is non-null,
\[
\rho\left(  0:v\right)  =-I+\frac{2}{Q\left(  v\right)  }v^{\dagger}v,
\]
the half turn about $\left[  v\right]  $. By the quadrance of an anchor
product lemma, the polynomial identity $P=0$ established in the proof of the
composition theorem reads
\[
c\left(  A_{v}\right)  c\left(  A_{u}\right)  =\rho\left(  1-\left\langle
v,u\right\rangle :v+u-v\times u\right)
\]
for all $v,u$ with $Q\left(  v\right)  ,Q\left(  u\right)  \neq-1$, with no
restriction on $\left\langle v,u\right\rangle $.

\begin{theorem}
[Half spread of a proportion]For a non-null proportion $\left(  x:v\right)  $
with $N=x^{2}+Q\left(  v\right)  $,
\[
p\left(  \rho\left(  x:v\right)  \right)  =\frac{Q\left(  v\right)  }{N},
\qquad1-p\left(  \rho\left(  x:v\right)  \right)  =\frac{x^{2}}{N},
\]
and
\[
\rho\left(  x:-v\right)  =\rho\left(  x:v\right)  ^{\dagger} =\rho\left(
x:v\right)  ^{-1}.
\]

\end{theorem}

\begin{proof}
Since $\operatorname*{tr}A_{v}=0$ and $\operatorname*{tr}A_{v}^{2}=-2Q\left(
v\right)  $, $\operatorname*{tr}\rho\left(  x:v\right)  =3-\frac{4Q\left(
v\right)  }{N}$, so $p=\frac{Q\left(  v\right)  }{N}$ and $1-p=\frac{x^{2}}%
{N}$. Replacing $v$ by $-v$ replaces $A_{v}$ by $A_{-v}=-A_{v}=A_{v}^{\dagger
}$ and leaves $A_{v}^{2}$ and $N$ unchanged, which passes to the adjoint; and
the adjoint of a rotation is its inverse.
\end{proof}

The product of proportions is the projectivization of the matrix product:
\[
\left(  x:v\right)  \otimes\left(  y:u\right)  \equiv\left(  xy-\left\langle
v,u\right\rangle : xu+yv-v\times u \right)  .
\]

\begin{theorem}
[Projective product]The non-null proportions form a group under $\otimes$. The
identity is $\left(  1:0\right)  $ and
\[
\left(  x:v\right)  ^{-1}=\left(  x:-v\right)  .
\]
The product is associative and total on non-null proportions, and the
quadrance class is multiplicative.
\end{theorem}

\begin{proof}
Under $\mu$ these are the invertible $2\times2$ matrices modulo non-zero
scalars, and $N$ is the determinant.
\end{proof}

\begin{theorem}
[Sandwich formula]Let $\alpha=\left(  x,v\right)  $ represent a non-null
proportion and identify $w\in\mathbb{F}^{3}$ with the pure dihedron $\left(
0,w\right)  $. Then
\[
w\,\rho\left(  x:v\right)  =\frac{\overline{\alpha}\otimes w\otimes\alpha}
{N\left(  \alpha\right)  }.
\]
The right side is again pure.
\end{theorem}

\begin{proof}
First $\overline{\alpha}\otimes w=\left(  x,-v\right)  \otimes\left(
0,w\right)  =\left(  \left\langle v,w\right\rangle ,xw+v\times w\right)  $.
Then
\[
\left(  \left\langle v,w\right\rangle ,xw+v\times w\right)  \otimes\left(
x,v\right)  =\left(  x\left\langle v,w\right\rangle -\left\langle xw+v\times
w,v\right\rangle ,\left\langle v,w\right\rangle v+x\left(  xw+v\times
w\right)  -\left(  xw+v\times w\right)  \times v\right)  .
\]
The scalar part is $x\left\langle v,w\right\rangle -x\left\langle
w,v\right\rangle -0=0$. In the vector part, $-\left(  xw\right)  \times
v=x\left(  v\times w\right)  $ and $-\left(  v\times w\right)  \times
v=v\times\left(  v\times w\right)  =\left\langle v,w\right\rangle v-Q\left(
v\right)  w$ by the vector triple product identity, so the vector part is
\[
\left(  x^{2}-Q\left(  v\right)  \right)  w +2x\left(  v\times w\right)
+2\left\langle v,w\right\rangle v.
\]
On the other side, by the cross product lemma and part 1 of the corollary of
Section \ref{sec:anchors}, $wA_{v}=v\times w$ and $wA_{v}^{2}=\left\langle
w,v\right\rangle v-Q\left(  v\right)  w$, so
\[
N\left(  \alpha\right)  \,w\rho\left(  x:v\right)  =\left(  x^{2}+Q\left(
v\right)  \right)  w+2x\left(  v\times w\right)  +2\left\langle
w,v\right\rangle v-2Q\left(  v\right)  w,
\]
which is the same.
\end{proof}

\begin{theorem}
[Projective rotation theorem]The map
\[
\left(  x:v\right)  \longmapsto\rho\left(  x:v\right)
\]
is a bijection from the non-null proportions of $P^{3}\left(  \mathbb{F}%
\right)  $ onto $SO\left(  1,2,\mathbb{F}\right)  $, and
\[
\rho\left(  \left(  x:v\right)  \otimes\left(  y:u\right)  \right)  =
\rho\left(  x:v\right)  \rho\left(  y:u\right)  .
\]
If $p\left(  \rho\right)  \neq1$, its inverse projective coordinate is
\[
\rho=\rho\left(  1+\operatorname*{tr}\rho:w\right)  , \qquad A_{w}=2\rho
^{as}.
\]
For a half turn one may take $\rho=\rho\left(  0:v\right)  $, where $v$ is any
non-zero row of $I+\rho$.
\end{theorem}

\begin{proof}
\emph{Multiplicativity}: with representatives $\alpha=\left(  x,v\right)  $
and $\beta=\left(  y,u\right)  $, the sandwich formula applied twice,
associativity, and $\overline{\alpha\otimes\beta}=\overline{\beta}%
\otimes\overline{\alpha}$ (the adjugate reverses products) give for any vector
$w$
\[
w\,\rho\left(  \alpha\right)  \rho\left(  \beta\right)  =\frac{\overline
{\beta}\otimes\left(  \overline{\alpha}\otimes w\otimes\alpha\right)
\otimes\beta}{N\left(  \alpha\right)  N\left(  \beta\right)  }=\frac
{\overline{\alpha\otimes\beta}\otimes w\otimes\left(  \alpha\otimes
\beta\right)  }{N\left(  \alpha\otimes\beta\right)  }=w\,\rho\left(
\alpha\otimes\beta\right)  .
\]
\emph{Surjectivity}: a rotation with $p\neq1$ is a cap (Section
\ref{sec:anchorrot}), hence $\rho\left(  1:w\right)  $ with $A_{w}=A\left(
\rho\right)  =\frac{2}{1+\operatorname*{tr}\rho}\rho^{as}$, which is the
stated recipe after rescaling by $1+\operatorname*{tr}\rho$; a rotation with
$p=1$ is a half turn by the half turn lemma, which is $\rho\left(  0:v\right)
$, and its axis vector spans the row space of $I+\rho_{\left[  v\right]
}=\frac{2}{Q\left(  v\right)  }v^{\dagger}v$. \emph{Injectivity}: by the half
spread of a proportion, caps ($x\neq0$, $p\neq1$) and half turns ($x=0$,
$p=1$) do not mix. On $x\neq0$, normalize $x=1$: injectivity is part 5 of the
theorem that caps are rotations. At infinity, distinct non-null lines give
distinct half turns by the half turns theorem, and $\left(  0:v\right)
,\left(  0:\lambda v\right)  $ are the same proportion.
\end{proof}

\begin{corollary}
[The Lorentz group is $PGL_{2}$]For every field of characteristic not two,
\[
SO\left(  1,2,\mathbb{F}\right)  \cong PGL_{2}\left(  \mathbb{F}\right)
=GL_{2}\left(  \mathbb{F}\right)  /\mathbb{F}^{\ast},
\]
where $\mathbb{F}^{\ast}$ denotes the non-zero scalars. Over $\mathbb{Q}$ the
rational Lorentz group is projective three space with the null quadric
removed. Over a finite field $\mathbb{F}_{q}$ with $q$ odd, the null
proportions number $\left(  q+1\right)  ^{2}$ and
\[
\left|  SO\left(  1,2,\mathbb{F}_{q}\right)  \right|  =q\left(  q^{2}%
-1\right)  .
\]

\end{corollary}

\begin{proof}
Under $\mu$, non-null dihedrons are invertible matrices and proportions are
matrices up to scalars. Over $\mathbb{F}_{q}$ the singular matrices number
$q^{4}-\left(  q^{2}-1\right)  \left(  q^{2}-q\right)  =q^{3}+q^{2}-q$
including zero, so the null proportions number $\left(  q^{3}+q^{2}%
-q-1\right)  /\left(  q-1\right)  =\left(  q+1\right)  ^{2}$, and $\left\vert
PGL_{2}\left(  \mathbb{F}_{q}\right)  \right\vert =\left(  q^{2}-1\right)
\left(  q^{2}-q\right)  /\left(  q-1\right)  =q\left(  q^{2}-1\right)  $.
\end{proof}

Over an ordered field the direction of time is detected by a single matrix
entry. Call a rotation $\rho$ \textbf{orthochronous} when the first coordinate
of $\left(  1,0,0\right)  \rho$, namely the entry $\rho_{11}$, is positive;
over $\mathbb{R}$ these are the transformations of the proper orthochronous
Lorentz group $SO^{+}\left(  1,2\right)  $.

\begin{lemma}
[Time orientation]For a non-null proportion $\left(  x:t:r:s\right)  $ with
$N=x^{2}+t^{2}-r^{2}-s^{2}$,
\[
\rho\left(  x:t:r:s\right)  _{11}=\frac{x^{2}+t^{2}+r^{2}+s^{2}}{N}.
\]
Consequently, over an ordered field, $\rho\left(  x:v\right)  $ is
orthochronous precisely when $N>0$, and the orthochronous rotations form a
subgroup $SO^{+}\left(  1,2,\mathbb{F}\right)  $.
\end{lemma}

\begin{proof}
The $\left(  1,1\right)  $ entry of $A_{v}$ is $0$. By part 1 of the corollary
of Section \ref{sec:anchors}, $A_{v}^{2}=v^{\dagger}v-Q\left(  v\right)  I$,
and $\left(  v^{\dagger}v\right)  _{11}=\left(  Gv^{T}\right)  _{1}v_{1}%
=t^{2}$, so $\left(  A_{v}^{2}\right)  _{11}=t^{2}-Q\left(  v\right)
=r^{2}+s^{2}$. Hence
\[
\rho_{11}=1+\frac{2\left(  r^{2}+s^{2}\right)  }{N}=\frac{x^{2}+t^{2}%
-r^{2}-s^{2}+2r^{2}+2s^{2}}{N}=\frac{x^{2}+t^{2}+r^{2}+s^{2}}{N}.
\]
The numerator is positive for a non-zero proportion over an ordered field, so
$\rho_{11}$ has the sign of $N$. The sign of $N$ is unchanged by rescaling,
and is multiplicative by the projective product theorem, so the rotations with
$N>0$ form a subgroup.
\end{proof}

For example, $\rho\left(  3:0:0:1\right)  _{11}=\frac{10}{8}=\frac{5}{4}$,
while $\rho\left(  2:1:2:3\right)  _{11}=\frac{18}{-8}=-\frac{9}{4}$.

Over $\mathbb{R}$ the sign of $N=\det\mu$ is projectively well defined, and by
the lemma the component $N>0$ is $SO^{+}\left(  1,2\right)  $. A
positive-determinant matrix can be normalized over $\mathbb{R}$ to determinant
one, giving the usual double cover
\[
SL_{2}\left(  \mathbb{R}\right)  \longrightarrow SO^{+}\left(  1,2\right)  .
\]
The component $N<0$ is the non-orthochronous component of $SO\left(
1,2,\mathbb{R}\right)  $.

\subsection{The null quadric and spinors}

\label{subsec:nullquadric}

The excluded projective points have $N=0$, so their matrices have rank one.

\begin{theorem}
[Rulings of the null quadric]A non-zero null dihedron has
\[
\mu\left(  \alpha\right)  =\kappa\varepsilon
\]
for a non-zero column $\kappa\in\mathbb{F}^{2}$ and a non-zero row
$\varepsilon\in\mathbb{F}^{2}$, each determined projectively. Holding $\left[
\kappa\right]  $ fixed gives one projective line on the null quadric; holding
$\left[  \varepsilon\right]  $ fixed gives another. The two families are each
parametrized by $P^{1}\left(  \mathbb{F}\right)  $. Lines from the same family
are disjoint and one line from each family meets in one point.
\end{theorem}

\begin{proof}
A non-zero singular $2\times2$ matrix has rank one, so its columns are
proportional to a single column $\kappa$, and it is $\kappa\varepsilon$ with
$\varepsilon$ the row of coefficients; $\left(  \lambda\kappa\right)  \left(
\lambda^{-1}\varepsilon\right)  $ is the only ambiguity. For fixed $\kappa$,
the matrices $\kappa\varepsilon$ with $\varepsilon$ ranging over
$\mathbb{F}^{2}$ form a two dimensional subspace, hence a projective line of
proportions; likewise for fixed $\varepsilon$. Two matrices $\kappa
\varepsilon,\kappa\varepsilon^{\prime}$ with $\left[  \varepsilon\right]
\neq\left[  \varepsilon^{\prime}\right]  $ are not proportional, so lines of
the same family are disjoint, while $\kappa\varepsilon$ is the unique common
point of the lines of $\left[  \kappa\right]  $ and $\left[  \varepsilon
\right]  $. The column lines and the row lines are each the points of
$P^{1}\left(  \mathbb{F}\right)  $.
\end{proof}

The column and row lines are the two projective spinor families. Thus the
spinors appear directly as the two rulings of the null quadric, as developed
in \cite{WildbergerDihedrons}. This is the projective geometry behind the
usual two-component spinor description \cite{PenroseRindler}.

The Euclidean companion has the same projective pattern but a different
four-dimensional algebra. Over $\mathbb{Q}$ the Euclidean quaternion algebra
is anisotropic, while the present split quaternion algebra is $M_{2}\left(
\mathbb{Q}\right)  $. Over finite fields both split.

\section{The obstruction over the rational numbers}

\label{sec:obstruction}

Every rotation is represented by a non-null projective matrix. Its determinant
is defined only up to a square, and this gives an arithmetic invariant. Write
$\left(  \mathbb{F}^{\ast}\right)  ^{2}$ for the non-zero squares,
$\mathbb{F}^{\ast}/\left(  \mathbb{F}^{\ast}\right)  ^{2}$ for the group of
\textbf{square classes}, and $\left[  c\right]  $ for the class of a non-zero
$c$.

\begin{theorem}
[Quadrance class]The map
\[
\chi:SO\left(  1,2,\mathbb{F}\right)  \longrightarrow\mathbb{F}^{\ast}/\left(
\mathbb{F}^{\ast}\right)  ^{2}
\]
which sends a rotation to the square class of $N\left(  x,v\right)  $ for any
projective representative is a well defined homomorphism. Moreover
\[
\chi\left(  \rho\right)  =\left[  1-p\left(  \rho\right)  \right]
\quad\hbox{if }p\left(  \rho\right)  \neq1,
\]
while for a half turn
\[
\chi\left(  \rho_{\left[  v\right]  }\right)  =\left[  Q\left(  v\right)
\right]  .
\]

\end{theorem}

\begin{proof}
Rescaling a representative multiplies $N$ by a square, and multiplication of
proportions multiplies $N$. For a non-half-turn use a representative $\left(
1:v\right)  $:
\[
N=1+Q\left(  v\right)  =\frac{1}{1-p},
\]
which has the same square class as $1-p$. For a half turn use $\left(
0:v\right)  $.
\end{proof}

\begin{corollary}
[Spinor norm]For non-null vectors $v_{1}$ and $v_{2}$,
\[
\chi\left(  \sigma_{v_{1}}\sigma_{v_{2}}\right)  =\left[  Q\left(
v_{1}\right)  Q\left(  v_{2}\right)  \right]  .
\]

\end{corollary}

\begin{proof}
Write $d\equiv\left\langle v_{1},v_{2}\right\rangle $. If $d\neq0$, the anchor
of two reflections theorem gives the anchor vector $\frac{1}{d}v_{1} \times
v_{2}$, so by the Lagrange identity
\[
\chi=\left[  1+\frac{Q\left(  v_{1}\times v_{2}\right)  }{d^{2}}\right]
=\left[  \frac{Q\left(  v_{1}\right)  Q\left(  v_{2}\right)  }{d^{2}}\right]
=\left[  Q\left(  v_{1}\right)  Q\left(  v_{2}\right)  \right]  .
\]
If $d=0$, then $v_{1}$ and $v_{2}$ are independent, $v_{1}\times v_{2}$ has
quadrance $Q\left(  v_{1}\right)  Q\left(  v_{2}\right)  \neq0$, and
$\sigma_{v_{1}}\sigma_{v_{2}}$ fixes $v_{1}\times v_{2}$ and negates $v_{1}$
and $v_{2}$, which span $\left(  v_{1}\times v_{2}\right)  ^{\perp}$. By the
half turns theorem it is $\rho_{\left[  v_{1}\times v_{2}\right]  }$, with
class $\left[  Q\left(  v_{1}\times v_{2}\right)  \right]  =\left[  Q\left(
v_{1}\right)  Q\left(  v_{2}\right)  \right]  $.
\end{proof}

By the two reflections theorem this computes $\chi$ on every rotation, and
identifies it with the classical \textbf{spinor norm} \cite{Dieudonne},
\cite{Lam}.

\begin{theorem}
[Surjectivity over $\mathbb{Q}$]The spinor norm
\[
\chi:SO\left(  1,2,\mathbb{Q}\right)  \longrightarrow\mathbb{Q}^{\ast}/\left(
\mathbb{Q}^{\ast}\right)  ^{2}
\]
is onto.
\end{theorem}

\begin{proof}
For any non-zero rational $c$,
\[
N\left(  \frac{c+1}{2},0,\frac{c-1}{2},0 \right)  = \left(  \frac{c+1}%
{2}\right)  ^{2} - \left(  \frac{c-1}{2}\right)  ^{2} =c.
\]
Thus every square class occurs.
\end{proof}

\begin{corollary}
[The rational normalization obstruction]A rational Lorentz transformation has
a rational determinant-one matrix representative precisely when its spinor
norm is trivial. These transformations form the image of $PSL_{2}\left(
\mathbb{Q}\right)  $ and a subgroup of infinite index in $SO\left(
1,2,\mathbb{Q}\right)  $.
\end{corollary}

\begin{proof}
A representative $\lambda\mu\left(  \alpha\right)  $ has determinant
$\lambda^{2}N\left(  \alpha\right)  $, which can equal $1$ for rational
$\lambda$ precisely when $N\left(  \alpha\right)  $ is a square. The square
classes of the primes, together with $\left[  -1\right]  $, are pairwise
distinct, so the quotient by the kernel is infinite.
\end{proof}

The same obstruction appears for normalized timelike split quaternions in
\cite{OzdemirErgin}. The boost
\[
\rho\left(  3:0:0:1\right)
\]
has $N=8$ and hence spinor norm $\left[  2\right]  $. It is a perfectly
rational Lorentz transformation, but no rational rescaling of its $2\times2$
matrix has determinant one. Over $\mathbb{R}$ there is no problem:
multiplication by $1/\sqrt{8}$ gives the usual element of $SL_{2}\left(
\mathbb{R}\right)  $. The obstruction is arithmetic, not geometric.

\subsection{Existence and causal character}

\label{subsec:existence}

\begin{theorem}
[Existence]Let $v$ be non-null and let $p\in\mathbb{F}$ with $p\neq0,1$. A
rotation with axis $\left[  v\right]  $ and half spread $p$ exists precisely
when
\[
Q\left(  v\right)  p\left(  1-p\right)
\]
is a non-zero square in $\mathbb{F}$. Equivalently, $Q\left(  v\right)  s$ is
a square, where
\[
s=4p\left(  1-p\right)
\]
is the rotation spread. When the condition holds there are exactly two such
rotations, mutually inverse, with anchor vectors $\pm\lambda v$. For $p=1$
there is exactly one, the half turn $\rho_{\left[  v\right]  }$, by the half
turn lemma.
\end{theorem}

\begin{proof}
A rotation with $p\neq1$ is a cap $c\left(  A_{w}\right)  $, and $w\neq0$
since $p\neq0$. Its fixed vectors form exactly the line $\left[  w\right]  $:
the eigenvalue $1$ of the characteristic polynomial $\left(  X-1\right)
\left(  X^{2}-2\left(  1-2p\right)  X+1\right)  $ is simple, since the
quadratic factor at $X=1$ equals $4p\neq0$. So the axis condition forces
$w=\lambda v$ with $\lambda\neq0$, and the half twist gives
\[
\lambda^{2}Q\left(  v\right)  =Q\left(  w\right)  =\frac{p}{1-p}.
\]
This is solvable for $\lambda$ precisely when $\frac{p}{\left(  1-p\right)
Q\left(  v\right)  }$ is a square; multiplying by the non-zero square $\left(
\left(  1-p\right)  Q\left(  v\right)  \right)  ^{2}$ identifies this class
with that of $Q\left(  v\right)  p\left(  1-p\right)  $, and multiplying by
$4$ gives the spread form. Conversely, when $\lambda$ exists, $Q\left(
\pm\lambda v\right)  =\frac{p}{1-p}\neq-1$, so the caps $c\left(
A_{\pm\lambda v}\right)  $ are defined, fix $v$, have half spread $p$ by the
half spread identities, and are mutually inverse.
\end{proof}

For a non-half-turn $\rho\neq I$ we take as its axis the line of its anchor
vector. Over an ordered field the causal type of this axis now gives the
familiar physical classification.

\begin{corollary}
[Half spread and causal type]Over an ordered field, let $\rho\neq I$ be an
orthochronous rotation which is not a half turn. Then:

1. a timelike axis has $0<p<1$, and gives an ordinary spatial rotation;

2. a spacelike axis has $p<0$, and gives a boost-type transformation;

3. a null axis has $p=0$, and gives a parabolic or null rotation.

A non-orthochronous rotation which is not a half turn has $p>1$ and a
spacelike axis.
\end{corollary}

\begin{proof}
Write $\rho=\rho\left(  1:v\right)  $ with $v$ the anchor vector, so
$N=1+Q\left(  v\right)  $, $p=Q\left(  v\right)  /N$ and $1-p=1/N$. If $\rho$
is orthochronous then $N>0$ by the time orientation lemma, so $p<1$ and $p$
has the sign of $Q\left(  v\right)  $. If $\rho$ is not orthochronous then
$N<0$, so $1-p<0$, that is $p>1$, and $Q\left(  v\right)  =pN<0$.
\end{proof}

Thus the sign ranges have a direct physical meaning. The boost in the
introduction has $p=-1/8$ and lies in $SO^{+}\left(  1,2\right)  $. The
spatial quarter turn has $p=1/2$. By contrast
\[
\rho\left(  2:1:2:3\right)
\]
has $N=-8$ and $p=3/2$; it is not orthochronous and reverses time orientation,
as its entry $\rho_{11}=-9/4$ shows.

\subsection{Causal and arithmetic classification}

\label{subsec:classification}

There are two useful classifications, and they should not be confused.

Over $\mathbb{R}$, for an orthochronous rotation, the causal character of the
fixed axis gives the physical classification:
\[%
\begin{array}
[c]{c|c}%
Q\left(  v\right)  >0 & \hbox{elliptic: spatial rotation}\\
Q\left(  v\right)  <0 & \hbox{hyperbolic: boost type}\\
Q\left(  v\right)  =0 & \hbox{parabolic: null rotation}.
\end{array}
\]
The non-orthochronous non-half-turns all have spacelike axes, by the previous
corollary, but are not boosts: for instance $\rho\left(  2:1:2:3\right)  $ has
eigenvalues $1$ and $-2\pm\sqrt{3}$.

Over a general field there is an additional arithmetic question: does the
semisimple part split over the field?

\begin{theorem}
[Arithmetic splitting]Let $\rho$ have non-null axis $\left[  v\right]  $ and
$p\neq0,1$. The quadratic factor of its characteristic polynomial,
\[
X^{2}-2\left(  1-2p\right)  X+1,
\]
has discriminant of square class
\[
\left[  -Q\left(  v\right)  \right]  .
\]
Hence the two non-trivial eigenvalues lie in $\mathbb{F}$ precisely when
$-Q\left(  v\right)  $ is a square in $\mathbb{F}$. We call the transformation
\textbf{split semisimple} in this case and \textbf{nonsplit semisimple} otherwise.
\end{theorem}

\begin{proof}
The discriminant is
\[
4\left(  1-2p\right)  ^{2}-4=-16p\left(  1-p\right)  .
\]
By the existence theorem, $\left[  p\left(  1-p\right)  \right]  =\left[
Q\left(  v\right)  \right]  $, so the discriminant has class $\left[
-Q\left(  v\right)  \right]  $.
\end{proof}

For example, a spacelike axis with $-Q(v)$ a non-square is still hyperbolic
over $\mathbb{R}$, but it is nonsplit over $\mathbb{Q}$. The axis $\left(
1,2,3\right)  $ has $Q=-12$, and $12$ is not a rational square, so the
orthochronous real transformations about this axis are boost-type although
their non-trivial eigen-directions are not rational.

\subsection{Ray proportions and spin}

\label{subsec:spin}

Over an ordered field a \textbf{ray proportion} is a non-zero $\left(
x,v\right)  $ modulo positive rescaling. Every projective proportion contains
exactly two rays. The dihedron product respects positive rescaling, so the
non-null rays form a group and
\[
\{\hbox{non-null rays}\} \longrightarrow SO\left(  1,2,\mathbb{F}\right)
\]
is two to one, with kernel the rays of $1$ and $-1$.

Over $\mathbb{R}$ each ray with $N>0$ has a unique representative with $N=1$.
Thus the positive-$N$ ray group is naturally $SL_{2}\left(  \mathbb{R}\right)
$, and the map
\[
SL_{2}\left(  \mathbb{R}\right)  \longrightarrow SO^{+}\left(  1,2,\mathbb{R}%
\right)
\]
is the usual spin double cover with kernel $\{\pm I\}$.

Over $\mathbb{Q}$ the situation is different. A rational ray can be normalized
to determinant one over $\mathbb{Q}$ only when its determinant is a rational
square. Thus the rational points of $Spin\left(  1,2\right)  \cong SL_{2}$
cover only $\ker\chi$, while rational rays give a two-to-one cover of the
whole group $SO\left(  1,2,\mathbb{Q}\right)  $. The ray cover and the
rational points of the spin group are therefore distinct arithmetic objects.

Rays also carry the orientation data of Section \ref{sec:orientation}. On a
non-null axis $\left[  v\right]  $ the two anchor vectors $\pm\lambda v$ give
mutually inverse rotations, and the choice between them is a choice of ray on
the anchor line. For timelike axes this is the classical sense of rotation;
for spacelike and null axes, where no metrical determinant decides it, the ray
is the invariant content of orientation.

This also clarifies the two rulings of the null quadric. The rank-one matrix
$\kappa\varepsilon$ carries a column spinor and a row spinor. These are the
projective spinor coordinates which survive on the null boundary.

\section{Concluding remarks}

\label{sec:conclusion}

\subsection{What the projective viewpoint adds}

The central formulas are classical. Rodrigues parameters, Cayley transforms,
split quaternions and the identification of the real Lorentz group with a
projective $2\times2$ matrix group all have long histories \cite{Rodrigues},
\cite{Cayley1}, \cite{Cockle}, \cite{PenroseRindler}. The point here is their
organization over a general field.

The half spread gives a field-valued measure of the amount of a
transformation. The anchor is recovered directly from
adjoint-antisymmetrization. Its composition law contains both the circular
tangent law and the hyperbolic half-rapidity law. Projectivization removes the
half-turn singularity, the forbidden denominator and the excluded affine
quadric at once. In the Minkowski case the resulting algebra is simply
$M_{2}\left(  \mathbb{F}\right)  $.

Over $\mathbb{Q}$ the projective formulation also reveals information which
normalization hides. The determinant square class is the spinor norm and takes
every value in $\mathbb{Q}^{\ast}/\left(  \mathbb{Q}^{\ast}\right)  ^{2}$.
Thus $PSL_{2}\left(  \mathbb{Q}\right)  $ accounts for only the trivial
spinor-norm class, while $PGL_{2}\left(  \mathbb{Q}\right)  $ gives all
rational Lorentz transformations.

The null quadric is equally natural in this language. It is the rank-one locus
of $M_{2}$, and its two rulings are the column and row spinor families. Within
the orthochronous group, the elliptic, hyperbolic and parabolic real types
become the timelike, spacelike and null cases of the same anchor geometry, and
the sign of the determinant $N$ separates the orthochronous component from the other.

\subsection{Computation}

Every construction uses a small number of field operations. Composition is a
$2\times2$ matrix product or the equivalent four component dihedron product.
The axis and half spread are obtained from an adjoint-antisymmetric part and a
trace. Equality of projective representatives is checked by cross
multiplication. Exact arithmetic over $\mathbb{Q}$ is available throughout.

This does not imply that projective coordinates are always numerically
superior to normalized floating-point coordinates. Their advantage here is
structural: they stay in the ground field, avoid square-root normalization,
and keep the exceptional loci visible.

\subsection{Open problems}

\begin{problem}
Classify the operations
\[
v\otimes u =\frac{v+u+\gamma\,v\times u} {1+\delta\,\left\langle
v,u\right\rangle }
\]
with $\gamma\neq0$ which are associative wherever defined. Conjugating the
anchor product and its opposite by the rescaling $v\mapsto\lambda v$ gives the
associative cases $\gamma=\pm\lambda$, $\delta=-\lambda^{2}$. Is
$\delta=-\gamma^{2}$ necessary apart from degenerate operations?
\end{problem}

\begin{problem}
Describe the finitely generated subgroups of $\ker\chi$ in $SO\left(
1,2,\mathbb{Q}\right)  $, and determine the spinor norms of finite-order
elements and natural arithmetic subgroups.
\end{problem}

\begin{problem}
Give an entirely projective description of the Thomas--Wigner rotation arising
from two non-collinear boosts, including a closed formula for its half spread
and its spinor norm in terms of the two boost anchors.
\end{problem}

\begin{problem}
Replace $t^{2}-r^{2}-s^{2}$ by a general non-degenerate ternary quadratic
form. The corresponding quaternion algebra should give the projective rotation
group in the same way, with the present split algebra and the Euclidean
quaternions of \cite{WildbergerEuclidean} as the two basic examples. The
vector algebra needed for a general form is in \cite{NotowidigdoThesis}.
\end{problem}

\begin{problem}
Develop the integral theory using primitive representatives $\left(
x:t:r:s\right)  $, where composition becomes an arithmetic problem for
integral $2\times2$ matrices and the split quadratic form $x^{2}+t^{2}%
-r^{2}-s^{2}$.
\end{problem}

\subsection{The projective viewpoint}

A real physicist may describe a spatial rotation by an angle and a boost by a
rapidity. The present theory keeps instead the algebraic data carried by the
anchor and then passes to a projective $2\times2$ matrix. The familiar
analytic parameters are recovered from these coordinates when the real field
is chosen, but they are not needed for the definitions or the composition law.

This is exactly parallel to the Euclidean companion. There the projective
algebra is the quaternion algebra; here it is the dihedron algebra $M_{2}$. In
both cases normalization selects only part of the rational arithmetic, while
projectivization gives the full rotation group.

\end{document}